\documentclass[12pt,psfig,reqno]{amsart}

\usepackage{amsfonts}
\usepackage{amscd}
\usepackage{amssymb,amsfonts,latexsym}
\usepackage{graphics,verbatim}
\usepackage{graphicx}
\usepackage{indentfirst}
\usepackage[usenames]{color} 
\usepackage[noadjust]{cite}
\usepackage{hyperref}

\makeatletter

\renewcommand\section{\@startsection {section}{1}{\z@}%
	{-3.5ex \@plus -1ex \@minus -.2ex}%
	{2.3ex \@plus.2ex}%
	{\centering\normalfont\bf}}

 \numberwithin{equation}{section}
\numberwithin{equation}{section}

\numberwithin{equation}{section}

\theoremstyle{plain}
\newtheorem{thm}{Theorem}[section]
\newtheorem{lemma}[thm]{Lemma}
\newtheorem{pro}[thm]{Proposition}
\newtheorem{cor}[thm]{Corollary}
\newtheorem{ex}[thm]{Example}
\newtheorem{de}[thm]{Definition}
\newtheorem{conj}[thm]{Conjecture}
\newtheorem{re}[thm]{Remark}

\newtheorem{thmx}{Theorem}

\newcommand{\supp}{\operatorname{supp}}

\begin{document}

	\title{Criteria for Spectral Measures}
	
	\author{Xin-Han Dong$^1$}
	\author{Zheng-Yi Lu$^{2\;*}$}
	\author{Xiao-Yu Yan$^3$}
	\author{Ming-Shu Yang$^1$}
	
	\date{\today}
	\thanks{This work was supported by the NNSF of China (Nos. 12371072, 12501111), Hunan Provincial Natural Science Foundation of China (No. 2025JJ60065), Guangxi Natural Science Foundation under Grant (No. 2025GXNSFBA069558). \\
		$^*$Corresponding author.}
	\address{$^1$School of Mathematical Sciences \& Center for Applied Mathematics of Guangxi, Guangxi Minzu University, Nanning, 530006, China;
		$^2$School of Mathematics, Hunan University, Changsha, Hunan 410082, China; and
		$^3$Key Laboratory of Computing and Stochastic Mathematics (Ministry of Education), School of Mathematics and Statistics, Hunan Normal University, Changsha,
		Hunan 410081, P.R. China.}
	
	\email{xhdong@hunnu.edu.cn\;(X.-H. Dong)}
	\email{zyluhnsd@163.com\;(Z.-Y. Lu)}
	\email{xyyan1103@163.com\;(X.-Y. Yan)}
	\email{msyang22@gxmzu.edu.cn\;(M.-S. Yang)}
	
	\maketitle \vskip 0.05in
	
	\begin{abstract}
		The criterion for the spectrality of a measure $\mu$ is a central topic in the theory of spectral measures. Jorgensen and Pedersen
		({\em J. Anal. Math.} \textbf{75} (1998), 185-228) introduced the criterion function $Q_{\Lambda}(\xi)$ and gave a necessary and sufficient condition for spectrality of $\mu$. In this paper, we prove that $Q_{\Lambda}(\xi)$ is real analytic in $\mathbb{R}^{d}$ when $\mu$ has compact support. This regularity yields a local-to-global uniqueness principle for $Q_{\Lambda}(\xi)$ and four equivalent conditions for $\mu$ to be spectral, which fill a gap in the literature regarding a property that has long lacked rigorous proof but is frequently cited. We then introduce the {\it non-uniform criterion condition}
		for infinite convolutions and prove that it implies spectrality. This criterion strictly extends the spectrality criterion based on
		the {\it equi-positive condition}. As an application, we construct a class of spectral measures to refute a conjecture posed in [Adv. Math. 349 (2019), p.123].
	\end{abstract}

	\tableofcontents
	
	\section {Introduction}
	Let $\mu$ be a Borel probability measure on $\mathbb{R}^d$. We call $\mu$ a \emph{spectral measure} if there exists a
	countable set $\Lambda\subset \mathbb{R}^d$ such that
	$$
	E_\Lambda:=\{e^{i2\pi  x\cdot\lambda}:\lambda\in\Lambda\}
	$$
	forms an orthogonal basis for $L^2(\mu)$. In this case, the set $\Lambda$ is called a $spectrum$ of $\mu$. We say that $\Lambda$ is an orthogonal set
	for $\mu$ if $E_{\Lambda}$ is an orthogonal set of $L^2(\mu)$. Spectral measures are closely connected to harmonic analysis, number theory, dynamical systems, and fractal geometry \cite{Dai_He_Lau, DH, Em, Jorgensen-Pedersen}.
	A spectral measure need not be the normalized restriction of Lebesgue measure to a bounded set. The first example of a singular, non-atomic spectral measure was constructed by Jorgensen and Pedersen
	\cite{Jorgensen-Pedersen}. Following this surprising discovery, the spectrality of fractal measures has emerged as an active area of research, and many further examples are now known \cite{Dai,DFY21,Dai_He_Lau,Dutkay-Han-Sun,Dutkay-H-Lai, LiuLuZhou}.
	These advances have helped shape harmonic analysis on fractals, which are used in image compression \cite{FW} and arise in
	mathematical physics \cite{BBM}.
	\par
	The primary challenge in studying the spectrality of fractal measures lies in verifying the completeness of a given orthogonal set
	of exponential functions. Jorgensen and Pedersen \cite{Jorgensen-Pedersen} established the following criterion for an
	orthogonal set $\Lambda$ to be a spectrum of $\mu$. We use the Fourier transform convention
	$$
	\hat{\mu}(\xi)=\int_{\mathbb{R}^d} e^{i2\pi \xi\cdot x}d\mu(x).
	$$
	
	\begin{thmx}\cite{Jorgensen-Pedersen}\label{thmA}
		Let $\mu$ be a probability measure on $\Bbb R^d$ with compact support, and let $\Lambda\subset \Bbb R^d$ be a countable
		subset with $0\in \Lambda$. Define
		\begin{align}\label{(1.1)}
			Q_{\Lambda}(\xi)=\sum_{\lambda\in \Lambda}|\hat{\mu}(\xi+\lambda)|^2=\sum_{\lambda\in\Lambda}\iint e^{i2\pi (\xi
				+\lambda)\cdot (x-y)}d\mu(x)d\mu(y),\;\;\xi\in\mathbb R^d.
		\end{align}
		Then:
		
		$(i)$\;\;\;$\Lambda$ is an orthogonal set for $\mu$ if and
		only if $Q_{\Lambda}(\xi)\leq 1$ for all $\xi\in\Bbb R^d$; in this case, $Q_\Lambda$ extends to an entire function on $\mathbb C^d$;
		
		$(ii)\;\;\Lambda$ is a spectrum of $\mu$ if and only if $Q_{\Lambda}(\xi)\equiv 1$ for all $\xi\in\Bbb R^d$.
	\end{thmx}

	Theorem \ref{thmA} is widely used to establish the spectrality of measures. However, in these applications, the following implication is often treated as immediate:
	\begin{align}\label{(1.2)}
		Q_{\Lambda}(\xi)\equiv 1 \text{ on } B(0,\delta)\quad\Longrightarrow\quad
		Q_{\Lambda}(\xi)\equiv 1 \text{ on } \mathbb{R}^d,
	\end{align}
	where $B(0,\delta)=\{x\in \Bbb R^d:|x|<\delta\}$. When $d=1$, \eqref{(1.2)} follows immediately from
	Theorem \ref{thmA} $(i)$ and the principle of uniqueness of analytic functions. Indeed, an analytic function on a domain $D\subseteq\mathbb C$ vanishes identically on $D$ if its zero set has an accumulation point in $D$. However, for $d\geq 2$, \eqref{(1.2)} is not obvious.
	If we use Theorem \ref{thmA} to prove \eqref{(1.2)}, the following principle of analytic continuation for several complex variables
	is a natural starting point.
	
	\begin{thmx}\cite[p.3]{Na}\label{thmB}
		Let $\Omega\subset \Bbb C^d$ be an open connected set, and let $f$ be holomorphic on $\Omega$. If $f$ vanishes on a non-empty open subset
		of $\Omega$, then $f\equiv 0$ on $\Omega$.
	\end{thmx}
	
	For $d\geq 2$, Theorem \ref{thmB} does not apply directly to \eqref{(1.2)}, since the real ball $B(0,\delta)$ is not open
	in $\mathbb C^d$. To fill this gap, we need to rely on the principle of analytic continuation for real analytic functions. We first recall the definition of real analytic functions.
	
	\begin{de}\cite[p.4]{Na}\label{def1.1}
		Let $\Omega$ be an open set of $\Bbb R^d$ and $f$ a (real or complex valued) function defined on $\Omega$. We say that $f$ is
		real analytic if for every
		$a\in \Omega$, there exists a neighborhood $U$ of $a$ and a power series $\sum c_{\alpha}(x-a)^{\alpha}$ converging to
		$f(x)$ for  $x\in U$.
	\end{de}
	
	To state our result, we need the following symbols. For $\alpha=(\alpha_1,\cdots, \alpha_d), \;\beta=(\beta_1, \cdots, \beta_d)\in \Bbb N^d$ and $x=(x_1,\cdots,x_d)\in\Bbb R^d$, we write
	$$
	x^{\alpha}=x_1^{\alpha_1}\cdots x_d^{\alpha_d}\;,\qquad |\alpha|=\sum_{i=1}^d\alpha_i,
	\qquad \alpha!=\prod_{j=1}^d(\alpha_j!),\qquad\sum_{\alpha\leq\beta}
	=\sum_{\alpha_1=0}^{\beta_1}\cdots \sum_{\alpha_d=0}^{\beta_d}.
	$$
	
	\begin{thm}\label{thm1.2}
		Let $\mu$ be a probability measure on $\Bbb R^d$ with compact support, and let $E_\Lambda=\{e^{i2\pi \xi\cdot \lambda}:
		\lambda\in\Lambda\}$  be an orthogonal set of $L^2(\mu)$ and $Q_{\Lambda}(\xi)$ be defined by \eqref{(1.1)}, where
		$\Lambda\subset \Bbb R^d$ is a countable subset with $0\in \Lambda$. Then $Q_{\Lambda}(\xi)$ is real analytic in $\Bbb R^d$, and its Taylor expansion at the origin is
		\begin{align}\label{(1.3)}
			Q_{\Lambda}(\xi)=&1+\sum_{n=2}^{\infty}d_n\sum_{|\beta|=n}
			C_{\beta}^n\sum_{\alpha\leq\beta}
			\;\frac{(-1)^{|\alpha|}\beta!}{\alpha!(\beta-\alpha)!}\;
			\sum_{\lambda\in\Lambda}\widehat{x^{\beta-\alpha}}(\lambda)
			\widehat{x^{\alpha}}(-\lambda)\xi^{\beta},\quad \xi\in\Bbb R^d,
		\end{align}
		where $d_n=(i2\pi )^n/n!,\; C^n_{\alpha}=n!/\alpha!$ and $\widehat{\varphi}(\lambda)=\int\varphi(x)e^{i2\pi \lambda\cdot x}d\mu(x)$.
	\end{thm}
	
	As a consequence of Theorem~\ref{thm1.2}, we obtain a new criterion for spectrality.
	
	\begin{thm}\label{thm1.3}
		With the hypothesis and notations of Theorem \ref{thm1.2},  the following  are equivalent: \\
		$(i)\;\;\;E_\Lambda$ is an orthogonal basis of $L^2(\mu)$;\\
		$(ii)$\;\;$Q_{\Lambda}(x)\equiv c$ on some non-empty open subset of $\Bbb R^d$;\\
		$(iii)$\;$Q_{\Lambda}(z)\equiv c$ on some non-empty open subset of $\Bbb C^d$;\\
		$(iv)$\;\;for any $\beta=(\beta_1,\cdots,\beta_d)\in\Bbb N^d\setminus\{0\}$, it holds that
		\begin{align}\label{(1.4)}
			\sum_{\alpha\leq \beta}\;\frac{(-1)^{|\alpha|}}{\alpha!(\beta-\alpha)!}\;
			\sum_{\lambda\in\Lambda}\widehat{x^{\beta-\alpha}}(\lambda)
			\widehat{x^{\alpha}}(-\lambda)=0.
		\end{align}
	\end{thm}
	
	\par
	Theorem \ref{thm1.3} gives \eqref{(1.2)} directly. It also shows
	that if \eqref{(1.4)} fails for some nonzero multi-index $\beta$,
	then $\Lambda$ is not a spectrum of $\mu$. See Corollary \ref{cor2.3}, Theorem \ref{thm2.4}, and Proposition \ref{pro2.5} for further consequences and applications.
	\par
	Applications of Theorem \ref{thmA} to fractal measures have led to spectrality criteria based on the \emph{equi-positive condition}, whose underlying idea was first used in the study of self-affine measures \cite{Dutkay-H-Lai} and later developed for Moran measures \cite{An-Fu-Lai,An-He-Li-2024}
	and more general infinite convolutions \cite{Li-Miao-Wang-2024-jfaa}. Next, we apply Theorem \ref{thm1.3} to obtain new spectrality
	criteria for infinite convolutions of the form \eqref{(1.5)}.
	\par
	For a nonempty finite set $A\subset\Bbb R^d$, the discrete
	measure $\delta_A$ on $A$ is defined by $\delta_A=\frac1{\# A}\sum_{e\in A}\delta_e$,
	where $\# A$ is the cardinality of $A$ and $\delta_e$ is the Dirac measure at $e$. Let $\{A_n\}_{n=1}^{\infty}$ be a sequence of nonempty finite subsets of $\Bbb R^d$. If the sequence of convolutions $\mu_n:=\delta_{A_1}*\delta_{A_2}*\cdots*\delta_{A_n}$ converges weakly to a Borel probability measure, we call the limit the infinite convolution of $\{\delta_{A_k}\} $, denoted by
	\begin{align}\label{(1.5)}
		\mu_{\{A_n\}}=\delta_{A_1}*\delta_{A_2}*\cdots.
	\end{align}
	Define the tail convolution of $\mu_{\{A_n\}}$ by $\mu_{>n}:=\delta_{A_{n+1}}*\delta_{A_{n+2}}*\cdots$.
	It follows that $\mu_{\{A_n\}}=\mu_n*\mu_{>n}$. By \cite{Liu}, the infinite convolution $\mu_{\{A_n\}}$  exists
	and has compact support whenever
	\begin{align}\label{(1.6)}
		\sum_{n=1}^{\infty}\max\{|a|: a\in A_n\}<\infty.
	\end{align}
	\par
	In the extended complex plane $\widehat{\Bbb C}$, the closed exterior of a circle is compact. To distinguish this situation, the compact sets mentioned in this paper are all closed and bounded sets.
	\par
	The study of infinite convolutions has a long history, with an early systematic treatment by Jessen and Wintner \cite{JW35}. Among the classical examples are the Bernoulli convolutions
	$$
	\mu_\rho=\delta_{\{\rho,-\rho\}}*\delta_{\{\rho^2,-\rho^2\}}*\cdots,
	\qquad 0<\rho<1.
	$$
	The absolute continuity and singularity of these measures have been
	studied since the 1930s \cite{PSS00}. The analysis of these convolutions involves tools from harmonic analysis, number theory,
	dynamical systems, and fractal geometry \cite{CNT,HL19,Shm,Solo}.
	Dai \cite{Dai} proved that $\mu_\rho$ is  a spectral measure if and only if
	$\rho^{-1}\in 2\mathbb Z$. This characterization was extended to
	$N$-Bernoulli convolutions in \cite{Dai_He_Lau}.
	\par
	For infinite convolutions of the form \eqref{(1.5)}, we use spectra of the partial convolutions to construct an orthogonal set and
	Fourier estimates for the tails to establish completeness. Suppose that  $(\mu_n, \Lambda_n)$ is a spectral pair with $0\in\Lambda_n\subseteq\Lambda_{n+1}$. We say that $\Lambda:=\cup_{n=1}^\infty\Lambda_n$ satisfies  the {\it uniform criterion condition} for $\mu_{\{A_n\}}$ if
	$$
	\varlimsup_{n\rightarrow\infty}\inf_{\lambda\in\Lambda_n}
	|\hat{\mu}_{>n}(\lambda)|>0.
	$$
	It is easy to prove that $\Lambda$ is a spectrum of $\mu_{\{A_n\}}$ under the above condition. Based on this observation, a natural question is whether $\Lambda$ can still be a spectrum of $\mu_{\{A_n\}}$ when $\inf_{\lambda\in\Lambda_n}|\hat{\mu}_{>n}(\lambda)|\to 0$.
	\par
	To answer this question, we introduce the {\it non-uniform criterion condition} (see Definition \ref{def1.4}) for infinite convolutions  $\mu_{\{A_n\}}$.
	For fixed $\delta>0$, $c>0$ and integers $m>n$, we write
	\begin{align*}
		S_{m,n}(c)=\{\lambda\in\Lambda_m\setminus\Lambda_n:
		\inf_{|\xi|<\delta}|\hat\mu_{>m}(\xi+\lambda)|^2\geq c\},
	\end{align*}
	and its complement in $\Lambda_m\setminus\Lambda_n$ is denoted by $R_{m,n}(c)$, that is,
	\begin{align*}
		R_{m,n}(c)=\big\{\lambda\in\Lambda_m\setminus\Lambda_n:
		\inf_{|\xi|<\delta}|\hat\mu_{>m}(\xi+\lambda)|^2<c\big\}.
	\end{align*}
	
	\begin{de}\label{def1.4}
		Let $\{A_n\}$ be a sequence of nonempty finite subsets of $\mathbb R^d$ satisfying \eqref{(1.6)}. We say that $\mu_{\{A_n\}}$ satisfies the {\it non-uniform criterion condition} if there exist a sequence of spectral pairs $(\mu_{m_j},\Lambda_{m_j})$ with $0\in\Lambda_{m_j}\subseteq \Lambda_{m_{j+1}}\subset \Bbb R^d$, a constant $\delta>0$ and
		two sequences $\{\kappa_j\},\{\sigma_j\}\subset (0,1]$ with $\sum_{j=1}^\infty \kappa_j\sigma_j=\infty$, such that
		\begin{align}\label{(1.7)}
			\lim_{j\rightarrow\infty}\inf\big\{|\hat\mu_{>m_j}(\xi+\lambda)|^2
			:\;|\xi|<\delta,\;\lambda\in\Lambda_{m_{j-1}}\big\}=1,
		\end{align}
		and that for all $|\xi|<\delta$ and $j\gtrsim 1$,
		\begin{align}\label{(1.8)}
			\sum_{\lambda\in S_{m_j,m_{j-1}}(\kappa_j)}|\hat\mu_{m_j}(\xi+\lambda)|^2\geq \sigma_j\sum_{\lambda\in R_{m_j,m_{j-1}}(\kappa_j)}|\hat\mu_{m_j}(\xi+\lambda)|^2.
		\end{align}
	\end{de}
	
	\begin{re}\label{Re1.5}
		In \eqref{(1.8)}, a sum over an empty index set is taken to be zero. Observing Theorem \ref{thm1.6} and its proof, we find that such a provision is reasonable. A stronger condition than \eqref{(1.8)} in Definition~\ref{def1.4} is
		\begin{equation}\label{(1.9)}
			\inf_{|\xi|<\delta,\;\lambda\in\Lambda_{m_j}\setminus
				\Lambda_{m_{j-1}}}|\hat\mu_{>m_j}(\xi+\lambda)|^2\geq \kappa_j\;\;(j\gtrsim  1)\;\;\;\text{with}\;\;\;\sum_j\kappa_j=\infty.
		\end{equation}
		Under \eqref{(1.9)}, $R_{m_j,m_{j-1}}(\kappa_j)=\emptyset$ for all such $j$, so \eqref{(1.8)} holds for $\sigma_j\equiv1$. Although verifying \eqref{(1.9)} is simpler than verifying \eqref{(1.8)}, Example \ref{ex4.6} gives a class of infinite convolutions admitting nested spectra for which \eqref{(1.7)} and \eqref{(1.8)} hold and \eqref{(1.9)} fails.
	\end{re}
	
	We apply Theorem \ref{thm1.3} to show that the \textit{non-uniform criterion condition} implies spectrality for infinite convolutions.
	
	\begin{thm}\label{thm1.6}
		Let $\{A_n\}$ be a sequence of nonempty finite subsets of $\mathbb R^d$ satisfying \eqref{(1.6)}.
		If $\mu_{\{A_n\}}$  satisfies the {\it non-uniform criterion condition}, then $\mu_{\{A_n\}}$ is a spectral
		measure with a spectrum $\Lambda=\cup_{j=1}^{\infty}\Lambda_{m_j}$, where $\Lambda_{m_j}$ is defined by Definition \ref{def1.4}.
	\end{thm}
	
	The following corollary is immediate from Theorem \ref{thm1.6} and Remark \ref{Re1.5}.
	
	\begin{cor}\label{cor1.7}
		Let $\{A_n\}$ be a sequence of nonempty finite subsets of $\mathbb R^d$ satisfying \eqref{(1.6)}. Suppose that there exists a sequence of spectral pairs $(\mu_{m_j},\Lambda_{m_j})$ with $0\in\Lambda_{m_j}\subseteq \Lambda_{m_{j+1}}\subset \Bbb R^d$ satisfying \eqref{(1.7)} and \eqref{(1.9)}.
		Then $\mu_{\{A_n\}}$ is a spectral measure with a spectrum $\Lambda=\cup_{j=1}^\infty\Lambda_{m_j}$.
	\end{cor}
	
	\par
	Applying Corollary \ref{cor1.7}, we obtain the following spectrality criterion involving a density condition on the digit sets.
	
	\begin{cor}\label{cor1.8}
		Let $p_n\in \Bbb Z\setminus\{0,\pm 1\},\; D_n\subset \Bbb Z$ satisfy $\max\{|p_n^{-1}d|:d\in D_n\}\lesssim n^\alpha$ for some $\alpha>0$, and
		\begin{align}\label{(1.10)}
			\limsup_{n\rightarrow\infty}\frac{\#\{x\in p_n^{-1}D_n:|x|\geq \gamma_{\alpha}\}}{\#D_n}\leq \gamma_\alpha,
		\end{align}
		where $\gamma_\alpha=\frac1{16}(1-2^{-\frac1{2\alpha}})$. Suppose that $\{p_n^{-1}D_n, L_n\}$
		is a compatible pair $($see \cite[Definition 2.1]{Strichartz}$)$ for some $L_n\subset \Bbb Z$. Then $\mu_{\{(p_n\cdots p_1)^{-1}D_n\}}$
		is a spectral measure with a spectrum in $\Bbb Z$.
	\end{cor}
	
	The upper bound of the upper limit in this corollary can be improved, for example, to $8\gamma_{\alpha}$, but proving it requires some effort, so let us ignore it.
	\par
	Below, we explore the relationship between the {\it non-uniform criterion condition} and the {\it equi-positive condition} \cite{An-Fu-Lai}.
	\par
	Let $M_d(\Bbb Z)$ denote the set of $d\times d$ integer matrices whose eigenvalues all have modulus greater than $1$.
	Let $p_n\in M_d(\Bbb Z)$ and $D_n$ be a nonempty finite subset of $\Bbb Z^d$. Put $P_n=p_np_{n-1}\cdots p_1$. Suppose that the sequence $\{P_n^{-1}D_n\}$ satisfies \eqref{(1.6)}. The proof of Theorem~1.1 in \cite{LMW} can be adapted to show that the infinite convolution
	$\mu_{\{p^{-1}_{m+1}\cdots p^{-1}_{m+n}D_{m+n}\}}:=\nu_{>m}$
	exists for each $m\geq1$.
	
	\begin{de}\cite{An-Fu-Lai}\label{def1.9}
		Let $\{p_n\}\subset M_d(\Bbb Z)$ satisfy $\sup_n\sup_{x\neq 0}(|p_n^{-1}x||x|^{-1})\leq r<1$ for some $r\in (0,1)$, and let $\{D_n\}$ be a sequence of nonempty finite subsets of $\Bbb Z^d$. We say that $\mu_{\{P_n^{-1}D_n\}}$ satisfies {\it the equi-positive condition} if
		there exists a subsequence $\{\nu_{>n_j}\}_{j=1}^{\infty}$ supported in a common compact set and an $\varepsilon\in (0,1)$ such that for every $x\in[0,1)^d$ and every $\nu_{>n_j}$, there exists $k_{x,\nu_{>n_j}}\in \Bbb Z^d$ with $k_{0,\nu_{>n_j}}=0$ satisfying
		\begin{align}\label{(1.11)}
			|\hat{\nu}_{>n_j}(x+k_{x,\nu_{>n_j}})|\geq \varepsilon.
		\end{align}
	\end{de}
	
	\begin{re}\label{Re1.10}
		Because $|\hat{\nu}_{>n_j}(0)|=1$, we may always take $k_{0,\nu_{>n_j}}=0$.  This choice
		ensures that the finite spectra constructed in the proof of Theorem \ref{thm1.11} are  nested. 
	\end{re}
	
	The {\it equi-positive condition} does not guarantee that $\mu_{\{P_n^{-1}D_n\}}$ is a spectral measure, it needs to be combined with the following assumption:
	\begin{align}\label{(1.12)}
		\text{For each $n$, there is}\; L_n\subset \Bbb Z^d\;\text{ such that}\;\{p_n^{-1}D_n, L_n\}\; \text{is a compatible pair}.
	\end{align}
	
	\begin{thmx}\label{thmC}
		Suppose that $\mu_{\{P_n^{-1}D_n\}}$ satisfies {\it the equi-positive condition} and that \eqref{(1.12)} holds. Then $\mu_{\{P_n^{-1}D_n\}}$ is a spectral measure with a spectrum in $\Bbb Z^d$.
	\end{thmx}
	
	Theorem \ref{thmC} is a higher-dimensional version of Theorem 3.2 in \cite{An-Fu-Lai}, and its proof is similar.
	
	\begin{thm}\label{thm1.11}
		If $\mu_{\{P_n^{-1}D_n\}}$ satisfies the
		{\it equi-positive condition} and if \eqref{(1.12)} holds,
		then it satisfies the {\it non-uniform criterion condition},
		but the converse is false.
	\end{thm}

	We are now turning to the study of a conjecture \cite[p.123]{An-Fu-Lai}. For infinite convolutions with specific structures, it is conjectured that the measure always satisfies
	the no-overlap condition, and that spectrality is equivalent to
	the existence of an equi-positive subsequence.
	
	\begin{conj}\cite[p.123]{An-Fu-Lai}\label{conj1.12}
		Suppose that $\{p^{-1}_nD_n,L_n\}$ is a compatible pair with $\gcd(D_n)=1$ for $n\geq1$ and that $\mu_{\{P_n^{-1}D_n\}}$ has a compact support. Then $\mu_{\{P_n^{-1}D_n\}}$ always has the no-overlap condition, and it is a spectral measure if and only if $\{\nu_{>m}\}_{m=1}^\infty$  has
		an equi-positive subsequence.
	\end{conj}
	
	Using Theorem \ref{thm1.6}, we construct the following class of counterexamples to Conjecture \ref{conj1.12}.
	
	\begin{thm}\label{thm1.13}
		For each $n\ge 1$, let $d_n\in 2\Bbb N^+,\;r_n\in\{2,3,\cdots\}$  satisfy
		\begin{align*}
			\lim_{n\rightarrow\infty}d_n=\infty\quad \text{and}\quad \sum_{n=1}^\infty\frac{1}{r_n^2d_n}=\infty.
		\end{align*}
		Let $p_n=2d_nr_n$ and $D_n=\{0,2,\cdots,2d_n-2\}\cup\{p_n+1,p_n+3,\cdots, p_n+2d_n-1\}$.
		Then $\mu_{\{P_n^{-1}D_n\}}$ is a  spectral measure satisfying the no-overlap condition, and $\{\nu_{>j}\}_{j=1}^\infty$
		has no  equi-positive subsequence.
	\end{thm}
	
	For instance, we take $d_n=2 n $ and $r_n=2$ in Theorem \ref{thm1.13}. Clearly, $\gcd(
	D_n)=1$. Set $L_n=2\{0,1,\cdots, 2d_n-1\}$. By Lemma \ref{lem4.1}, $\{p^{-1}_nD_n,L_n\}$ is a compatible pair.
	Since $r_n^2d_n=8n$, Theorem \ref{thm1.13} gives a concrete counterexample to Conjecture \ref{conj1.12}.
	Further applications of Theorem \ref{thm1.6} are given in \cite{DWYY}.
	
	\medskip
	
	The paper is organized as follows. In Section \ref{section2}, we prove that $Q_\Lambda(\xi)$ is real analytic (Theorem \ref{thm1.2}) and use this regularity to derive a spectrality criterion (Theorem~\ref{thm1.3}). Section \ref{section3}  focuses on the {\it non-uniform criterion condition}
	and contains the proofs of Theorem \ref{thm1.6}, Corollary \ref{cor1.8} and Theorem \ref{thm1.11}. In Section  \ref{section4}, we prove Theorem \ref{thm1.13} and thereby obtain a class of counterexamples to Conjecture \ref{conj1.12}.
	
	\bigskip
	
	\section {Regularity of $Q_{\Lambda}(\xi)$ and equivalent conditions for spectrality}\label{section2}
	
	The main purpose of this section is to prove Theorems \ref{thm1.2} and \ref{thm1.3}. We also give a preliminary application. Further applications are
	presented in Section \ref{section3}.
	
	\begin{proof}[Proof of Theorem \ref{thm1.2}]
		According to the definition of real analytic functions, it suffices to show that $Q_{\Lambda}(\xi)$ can be expressed as a Taylor
		series at any point $a=(a_1,\cdots, a_d)
		\in \Bbb R^d$. Expanding the exponential in \eqref{(1.1)} at $\xi=a$ gives
		$$
		e^{i2\pi (\xi+\lambda)\cdot (x-y)}=\sum_{n=0}^{\infty}d_n(\sum_{i=1}^d(\xi_i-a_i)(x_i-y_i))^n
		e^{i2\pi (a+\lambda)\cdot (x-y)}.
		$$
		This expansion can be connected to the multinomial theorem \cite[p.16]{KP}:
		\begin{align}\label{(2.1)}
			(t_1+\cdots +t_d)^n=\sum_{|\beta|=n}C^n_{\beta}\;t_1^{\beta_1}\cdots  t_d^{\beta_d}.
		\end{align}
		It follows that
		\begin{align*}
			e^{i2\pi(\xi+\lambda)\cdot (x-y)}&=\sum_{n=0}^{\infty}d_n\sum_{|\beta|=n}C^n_{\beta}(x-y)^{\beta}
			(\xi-a)^{\beta}e^{i2\pi(a+\lambda)
				\cdot (x-y)}:=\sum_{n=0}^{\infty}A_n.
		\end{align*}
		Since $\mu$ has compact support, we choose $r>0$ such that $\supp\mu\subseteq B(0,r)$. Thus
		$$
		\iint|(x-y)^{\beta}|d\mu(x)d\mu(y)=\iint|\prod_{i=1}^d
		(x_i-y_i)^{\beta_i}|d\mu(x)d\mu(y)\leq (2r)^{|\beta|}.
		$$
		For $|\xi-a|\leq R$, we have
		\begin{align*}
			\iint |A_n|d\mu(x)d\mu(y)\leq |d_n|\sum_{|\beta|=n}C_{\beta}^n(2r)^{|\beta|}R^{|\beta|}=\frac{(4\pi drR)^n}{n!}.
		\end{align*}
		By the double integral representation of $|\hat{\mu}(\xi+\lambda)|^2$
		in \eqref{(1.1)} and \cite[Theorem 1.38, p.29]{Ru}, we derive
		\begin{align}\label{(2.2)}
			|\hat{\mu}(\xi+\lambda)|^2=\sum_{n=0}^{\infty}d_n\sum_{|\beta|=n}
			C_{\beta}^n\iint (x-y)^{\beta}e^{i2\pi(a+\lambda)\cdot (x-y)}
			d\mu(x)d\mu(y) (\xi-a)^{\beta}.
		\end{align}
		This shows that $|\hat{\mu}(\xi+\lambda)|^2$ is real analytic in $\Bbb R^d$ for each fixed $\lambda\in\Lambda$.
		Expanding via the binomial theorem gives
		\begin{align*}
			\prod_{i=1}^d(x_i-y_i)^{\beta_i}=\sum_{\alpha_1=0}^{\beta_1}
			\frac{\beta_1!(-1)^{\alpha_1}}{\alpha_1!(\beta_1-\alpha_1)!}
			x_1^{\beta_1-\alpha_1}y_1^{\alpha_1}
			\cdots\sum_{\alpha_d=0}^{\beta_d}\frac{\beta_d!(-1)^{\alpha_d}}
			{\alpha_d!(\beta_d-\alpha_d)!}x_d^{\beta_d-\alpha_d}y_d^{\alpha_d},
		\end{align*}
		which yields
		\begin{align}\label{(2.3)}
			(x-y)^{\beta}&
			=\sum_{\alpha\leq \beta}\;\frac{(-1)^{|\alpha|}\beta!}{\alpha!(\beta-\alpha)!}
			x^{\beta-\alpha}y^{\alpha}.
		\end{align}
		Substituting \eqref{(2.3)} into \eqref{(2.2)}, we obtain
		\begin{align}\label{(2.4)}
			|\hat{\mu}(\xi+\lambda)|^2=\sum_{n=0}^{\infty}d_n\sum_{|\beta|=n}
			C_{\beta}^n\sum_{\alpha\leq\beta}\;\frac{(-1)^{|\alpha|}\beta!}
			{\alpha!(\beta-\alpha)!}
			\;\widehat{\varphi_a}(\lambda)\widehat{\psi_a}(-\lambda)(\xi-a)^{\beta},
		\end{align}
		where $\varphi_a(x)=x^{\beta-\alpha}e^{i2\pi a\cdot x},\;\psi_a(x)=x^{\alpha}e^{-i2\pi a\cdot x}$. Since $E_\Lambda$ and $E_{-\Lambda}$ are both orthogonal sets of $L^2(\mu)$, the Cauchy--Schwarz and Bessel inequalities give
		\begin{align}\label{(2.5)}
			\sum_{\lambda\in \Lambda}|\widehat{\varphi_a}(\lambda)\widehat{\psi_a}(-\lambda)|&\leq
			(\sum_{\lambda\in\Lambda}|\widehat{\varphi_a}(\lambda)|^2)^{\frac 12}(\sum_{\lambda\in\Lambda}
			|\widehat{\psi_a}(-\lambda)|^2)^{\frac 12}\leq  \|\varphi_a\|_{L^2(\mu)}\|\psi_a\|_{L^2(\mu)}.
		\end{align}
		Clearly,
		$$
		\|\psi_a\|_{L^2(\mu)}=(\int |x_1^{\alpha_1}\cdots x_d^{\alpha_d}|^2d\mu(x))^{1/2}\leq r^{|\alpha|},
		$$
		and similarly, $\|\varphi_a\|_{L^2(\mu)}\leq r^{|\beta|-|\alpha|}$. Hence, the product of two norms in \eqref{(2.5)} has an upper bound $r^{|\beta|}$.
		Let $B_n(\lambda)$ denote the general term of the series in \eqref{(2.4)}. For $|\xi-a|\le R$, we have
		\begin{align*}
			\sum_{\lambda\in\Lambda}|B_n(\lambda)|&\leq |d_n|\sum_{|\beta|=n}C_{\beta}^n\sum_{\alpha\leq\beta}\;\frac{\beta!}
			{\alpha!(\beta-\alpha)!}\;\sum_{\lambda\in\Lambda}|\widehat{\varphi_a}
			(\lambda)\widehat{\psi_a}(-\lambda)| R^n\\
			&\leq |d_n|\sum_{|\beta|=n}C_{\beta}^n\sum_{\alpha\leq\beta}\;
			\frac{\beta!}{\alpha!(\beta-\alpha)!}\;(rR)^n\;
			(\text{by}\;\eqref{(2.5)})\\
			&=|d_n|\sum_{|\beta|=n}C_{\beta}^n\prod_{i=1}^d(rR+rR)^{\beta_i}\;
			(\text{by}\;\eqref{(2.3)})\\
			&=\frac{(2\pi)^n}{n!}(2drR)^n\;(\text{by}\;\eqref{(2.1)}).
		\end{align*}
		This  estimate shows that the series $\sum_{n=0}^{\infty}\sum_{\lambda\in\Lambda}B_n(\lambda)$ converges uniformly and absolutely on any compact subset
		of $\Bbb R^d$. Consequently, the order of summation in $\sum_{n\geq 0}\sum_{\lambda\in\Lambda}$ may be interchanged. Summing \eqref{(2.4)} over $\lambda\in\Lambda$ and separating the $n=0$ term, we obtain
		\begin{align}\label{(2.6)}
			Q_{\Lambda}(\xi)&=Q_{\Lambda}(a)+\sum_{n=1}^{\infty}d_n\sum_{|\beta|=n}
			C_{\beta}^n\sum_{\alpha\leq\beta}\;\frac{(-1)^{|\alpha|}
				\beta!}{\alpha!(\beta-\alpha)!}\;
			\sum_{\lambda\in\Lambda}\widehat{\varphi_a}(\lambda)\widehat{\psi_a}
			(-\lambda)(\xi-a)^{\beta}.
		\end{align}
		The same estimate shows that the series in \eqref{(2.6)} converges uniformly and absolutely on any compact subset of $\Bbb R^d$. Since the point $a$ is arbitrary, $Q_{\Lambda}(\xi)$ is real analytic in $\Bbb R^d$.
		
		Since $0\in\Lambda$ and $E_{\Lambda}$ is orthogonal in $L^2(\mu)$, we have $\hat\mu(\lambda)=0$ for $\lambda\in\Lambda\setminus\{0\}$. Thus $Q_\Lambda(0)=|\hat{\mu}(0)|^2=1$. By Theorem \ref{thmA} $(i)$, $Q_\Lambda(\xi)\le 1$, so $Q_\Lambda(\xi)$ attains its maximum at $0$. Substituting $a=0$ into \eqref{(2.6)} yields
		\begin{align*}
			Q_{\Lambda}(\xi)=&1+\sum_{n=2}^{\infty}d_n\sum_{|\beta|=n}
			C_{\beta}^n\sum_{\alpha\leq\beta}
			\;\frac{(-1)^{|\alpha|}\beta!}{\alpha!(\beta-\alpha)!}\;
			\sum_{\lambda\in\Lambda}\widehat{x^{\beta-\alpha}}
			(\lambda)\widehat{x^{\alpha}}(-\lambda)\xi^{\beta},\;\;\;\xi\in\Bbb R^d.
		\end{align*}
		This proves \eqref{(1.3)}.
	\end{proof}
	
	\par
	The following proposition shows that the compact support assumption in Theorem \ref{thm1.2} cannot be dropped.
	
	\begin{pro}\label{pro2.1}
		There exist a probability measure $\mu$ on $\Bbb R$ without compact support and an orthogonal set $\Lambda\ni 0$ for $\mu$ such that  $Q_{\Lambda}(\xi)$
		is not real analytic in $\Bbb R$.
	\end{pro}
	
	\begin{proof}
		Let $a>0$ and define
		\begin{align*}
			f(x)=\frac1{2\pi(1+x^2)}+\frac1{2\pi(1+(x-a)^2)},\;\;x\in \Bbb R.
		\end{align*}
		We introduce the measure
		\begin{align*}
			\mu(A)=\int_{A}f(x)dx,\;\;\; \text{for every Borel set }A \subseteq\Bbb R.
		\end{align*}
		It is easy to verify that $\mu$ is a probability measure on $\Bbb R$ whose support is not compact.
		\par
		First, we calculate  the Fourier transform $\hat\mu(\xi)$. By the Radon-Nikodym Theorem,
		$f$ is the Radon-Nikodym derivative of $\mu$ with respect to Lebesgue measure, i.e., $f=\frac{d\mu}{dx}.$
		Then
		\begin{align}\label{(2.7)}
			\hat{\mu}(\xi)=\int_{-\infty}^{\infty} e^{i2\pi \xi x}d\mu(x)=\frac12(e^{i2\pi \xi a}+1)\int_{-\infty}^{\infty} \frac{e^{i2\pi \xi x}}{\pi(1+x^2)}dx.
		\end{align}
		Applying the residue theorem, a simple calculation gives
		\begin{align*}
			\hat\mu(\xi)=\frac12(e^{i2\pi \xi a}+1)e^{-2\pi |\xi|},\quad \xi\in\Bbb R.
		\end{align*}
		\par
		We proceed to construct an orthogonal set $\Lambda$ for $\mu$ such that $Q_{\Lambda}(\xi)$ is not real analytic in $\Bbb R$.
		A direct calculation shows that the set of zeros of $\hat\mu(\xi)$ is $\mathcal Z({\hat\mu})=\frac 1{2a}(\Bbb Z\backslash 2 \Bbb Z)$. Take $\Lambda=\{0,\frac1{2a}\}$.
		Since $\Lambda-\Lambda\subset \mathcal Z(\hat\mu)\cup \{0\}$, $\Lambda$ is an orthogonal set for $\mu$.
		Note that for $\xi\in\Bbb R$, we have
		\begin{align*}
			Q_{\Lambda}(\xi)=\sum_{\lambda\in\Lambda}|\hat\mu(\xi+\lambda)|^2=\frac 12e^{-4\pi |\xi|}(1+\cos{2\pi \xi a})+\frac 12e^{-4\pi |\xi+\frac1{2a}|}
			(1-\cos{2\pi \xi a}).
		\end{align*}
		A straightforward evaluation gives
		\begin{align*}
			\lim_{\xi\rightarrow 0^+}\frac{Q_{\Lambda}(\xi)-Q_{\Lambda}(0)}{\xi}=-4\pi\quad \text{and} \quad \lim_{\xi\rightarrow 0^-}\frac{Q_{\Lambda}(\xi)-Q_{\Lambda}(0)}{\xi}=4\pi.
		\end{align*}
		This implies that $Q_{\Lambda}(\xi)$ is not differentiable at $\xi=0$ and hence is not real analytic in $\mathbb R$.
	\end{proof}
	
	From Theorem \ref{thmA}, $Q_{\Lambda}(\xi)$ admits an analytic continuation to $\Bbb C^d$ \cite{Jorgensen-Pedersen}, and hence it has a Taylor expansion at any point $b\in \Bbb C^d$. To prove that $(iv)$ implies $(iii)$ in  Theorem \ref{thm1.3}, we need to show that $Q_{\Lambda}(\xi)$,
	whether regarded as a real analytic function in $\Bbb R^d$ or as an entire function in $\Bbb C^d$, has the same Taylor coefficients at the origin.
	\par
	In \cite{Jorgensen-Pedersen}, the authors prove that $Q_{\Lambda}(\xi)$ is an entire function in $\Bbb C^d$ via an approximation method
	that relies on the theory of normal families together with the theorems of Montel and Vitali. Here we provide a direct proof.
	
	\begin{thm}\label{thm2.2}
		With the hypothesis of Theorem \ref{thm1.2}, $Q_{\Lambda}(z)$ is holomorphic in $\Bbb C^d$, and its Taylor expansion at $z=0$ is
		\begin{align*}
			Q_{\Lambda}(z)=&1+\sum_{n=2}^{\infty}d_n\sum_{|\beta|=n}C_{\beta}^n
			\sum_{\alpha\leq\beta}\;\frac{(-1)^{|\alpha|}\beta!}
			{\alpha!(\beta-\alpha)!}\;\sum_{\lambda\in\Lambda}
			\widehat{x^{\beta-\alpha}}(\lambda)\widehat{x^{\alpha}}(-\lambda)
			z^{\beta},\;\; z\in\Bbb C^d.
		\end{align*}
	\end{thm}
	
	\begin{proof}
		For fixed $b=(b_1,\cdots, b_d)\in \Bbb C^d$, similar to \eqref{(2.4)},
		\begin{align*}
			|\hat{\mu}(\xi+\lambda)|^2=\sum_{n=0}^{\infty}d_n\sum_{|\beta|=n}
			C_{\beta}^n\sum_{\alpha\leq\beta}\;
			\frac{(-1)^{|\alpha|}\beta!}{\alpha!(\beta-\alpha)!}\;
			\widehat{\varphi_b^*}(\lambda)\widehat{\psi_b^*}(-\lambda)
			(\xi-b)^{\beta},\quad \xi\in\mathbb R^d,\; \lambda\in\Lambda,
		\end{align*}
		where $\varphi^*_b(x)=x^{\beta-\alpha}e^{i2\pi b\cdot x},\; \psi^*_b(x)=x^{\alpha}e^{-i2\pi b\cdot x}$. Since $E_\Lambda$ and $E_{-\Lambda}$ are both orthogonal sets of $L^2(\mu)$, the Cauchy--Schwarz and Bessel inequalities give
		\begin{align*}
			\sum_{\lambda\in \Lambda}|\widehat{\varphi_b^*}(\lambda)\widehat{\psi_b^*}(-\lambda)|
			&\leq
			(\sum_{\lambda\in\Lambda}|\widehat{\varphi^*_b}(\lambda)|^2)^{\frac 12}(\sum_{\lambda\in\Lambda}
			|\widehat{\psi^*_b}(-\lambda)|^2)^{\frac 12}\leq  \|\varphi^*_b\|_{L^2(\mu)}\|{\psi^*_b}\|_{L^2(\mu)}.
		\end{align*}
		Since $\sum_{j=1}^d|x_j{\rm Im}b_j|\leq r|{\rm Im}b|$ for  $x\in\supp\mu$, we have
		\begin{align*}
			\|{\psi^*_b}\|_{L^2(\mu)}&=(\int |x_1^{\alpha_1}\cdots x_d^{\alpha_d}|^2e^{4\pi
				\sum_{j=1}^dx_j{\rm Im}\;b_j}d\mu(x))^{1/2}\leq r^{|\alpha|}e^{2\pi r|{\rm Im}b|}.
		\end{align*}
		Similarly, $\|\varphi^*_b\|_{L^2(\mu)}\leq r^{|\beta|-|\alpha|}e^{2\pi r|{\rm Im}b|}$. Hence,
		\begin{align*}
			\sum_{\lambda\in \Lambda}|\widehat{\varphi_b^*}(\lambda)\widehat{\psi_b^*}(-\lambda)|&
			\leq r^{|\beta|}e^{4\pi r|{\rm Im}b|}.
		\end{align*}
		Analogous to the derivation of \eqref{(2.6)}, we obtain
		\begin{align}\label{(2.8)}
			Q_{\Lambda}(\xi)&=\sum_{n=0}^{\infty}d_n\sum_{|\beta|=n}
			C_{\beta}^n\sum_{\alpha\leq \beta}\;\frac{(-1)^{|\alpha|}\beta!}{\alpha!(\beta-\alpha)!}\;
			\sum_{\lambda\in\Lambda}\widehat{\varphi_b^*}(\lambda)
			\widehat{\psi_b^*}(-\lambda)(\xi-b)^{\beta},\quad\xi\in\Bbb R^d.
		\end{align}
		By the preceding estimate, the series in \eqref{(2.8)} converges absolutely and uniformly on every closed ball $|\xi-b|\le R$. Hence $Q_\Lambda(z)$ has a Taylor expansion at each $b\in \Bbb C^d$, and $Q_{\Lambda}(\xi)$ extends analytically to $\Bbb C^d$.

		\par
		We now prove that $Q_{\Lambda}(\xi)$, whether regarded as a real analytic function in $\Bbb R^d$ or as a holomorphic function in $\Bbb C^d$,
		has the same Taylor coefficients at the origin.
		Noting that $\varphi_0(x)=\varphi_0^*(x)=x^{\beta-\alpha}$ and $\psi_0(x)=\psi_0^*(x)=x^{\alpha}$, we have
		$$
		\widehat{\varphi_0}(\lambda)\widehat{\psi_0}(-\lambda)=
		\widehat{\varphi_0^*}(\lambda)\widehat{\psi_0^*}(-\lambda)
		=\widehat{x^{\beta-\alpha}}(\lambda)\widehat{x^{\alpha}}(-\lambda).
		$$
		Comparing \eqref{(2.8)} at $b=0$ with \eqref{(1.3)}, we conclude that the two expansions have identical Taylor coefficients.
	\end{proof}
	
	We now turn to the proof of Theorem \ref{thm1.3}.
	
	\begin{proof}[Proof of Theorem \ref{thm1.3}]
		We first prove $(i)\Rightarrow (iv)$.
		For fixed $\beta=(\beta_1,\cdots,\beta_d)\in\Bbb N^d$ with $|\beta|=n\geq 1$, \eqref{(2.6)} at $a=0$ gives
		\begin{align*}
			\frac 1{\beta!}\frac{\partial ^nQ_{\Lambda}(\xi)}{\partial\xi_1^{\beta_1}\cdots
				\partial\xi_d^{\beta_d}}\Big |_{\xi=0}&=
			d_nC_{\beta}^n\sum_{\alpha\leq\beta}\;
			\frac{(-1)^{|\alpha|}\beta!}{\alpha!(\beta-\alpha)!}\;
			\sum_{\lambda\in\Lambda}\widehat{x^{\beta-\alpha}}(\lambda)
			\widehat{x^{\alpha}}(-\lambda).
		\end{align*}
		By Theorem \ref{thmA} $(ii)$, $Q_{\Lambda}(\xi)\equiv 1$ for all $\xi\in\Bbb R^d$, so the left-hand side of the above equation vanishes.
		Since $d_nC_{\beta}^n\beta!\not=0$, $(iv)$ follows.
		\par
		$(iv)\Rightarrow (iii)$ follows directly  from Theorem \ref{thm2.2}.
		\par
		Next, we prove $(iii)\Rightarrow(ii)$. Applying Theorem \ref{thmB} to $Q_\Lambda(z)-c$, we obtain
		$Q_\Lambda(z)\equiv c$ in $\mathbb C^d$, so $(ii)$ holds.
		\par
		Finally, we prove $(ii)\Rightarrow (i)$. By Theorem \ref{thm1.2}, $Q_{\Lambda}(\xi)$  is real analytic in $\Bbb R^d$.
		Recall the principle of analytic continuation for real analytic functions \cite[Remarks, p.3-4]{Na}:
		{\it Let $\Omega\subset\Bbb R^d$ be an open connected set, and let $f$ be real analytic on $\Omega$. If $f$ vanishes on a
			non-empty open subset of $\Omega$, then $f\equiv 0$ on $\Omega$}. Applying this principle to $Q_\Lambda(\xi)-c$ gives $Q_\Lambda(\xi)\equiv c$ in $\mathbb R^d$. Since $Q_\Lambda(0)=1$, we have $c=1$. Thus $(i)$ holds by Theorem \ref{thmA} $(ii)$.
		\par
		The proof of  Theorem \ref{thm1.3} is complete.
	\end{proof}
	
	Theorems \ref{thm1.2} and \ref{thmA} yield the following interesting corollary.

	\begin{cor}\label{cor2.3}
		With the hypothesis of Theorem \ref{thm1.2}, if $\Lambda$ is not a spectrum of $\mu$, then $Q_{\Lambda}(\xi)$ is not a polynomial.
	\end{cor}
	
	\begin{proof}
		If $Q_{\Lambda}(\xi)$ is a polynomial, by \eqref{(1.3)}, then there is a positive integer $N$ satisfying
		\begin{align*}
			Q_{\Lambda}(\xi)&=1+\sum_{n=2}^{N}d_n\sum_{|\beta|=n}
			C_{\beta}^n\sum_{\alpha\leq\beta}
			\;\frac{(-1)^{|\alpha|}\beta!}{\alpha!(\beta-\alpha)!}\;
			\sum_{\lambda\in\Lambda}\widehat{x^{\beta-\alpha}}(\lambda)
			\widehat{x^{\alpha}}(-\lambda)\xi^{\beta},\quad\xi\in\Bbb R^d.
		\end{align*}
		It follows from $Q_{\Lambda}(\xi)\not\equiv c$ that $Q_{\Lambda}(\xi)$ is unbounded on $\mathbb R^d$. However, by Theorem \ref{thmA} $(i)$,
		we obtain $Q_{\Lambda}(\xi)\in [0, 1]$ for $\xi\in \Bbb R^d$,  a contradiction. Thus, the Taylor expansion \eqref{(1.3)} has infinitely
		many non-zero coefficients.
	\end{proof}
	
	When $d=1$, the Taylor expansion in \eqref{(1.3)} has a more explicit form because the only multi-index of order $n$ is $\beta=n$, for which $C_\beta^n=1$. This simplification, together with Theorem \ref{thm1.3}, gives the following one-dimensional criterion for spectrality.
	
	\begin{thm}\label{thm2.4}
		With the hypothesis of Theorem \ref{thm1.2}, if $d=1$, then
		\begin{align*}
			Q_{\Lambda}(\xi)&=1+\sum_{n=2}^{\infty}(i2\pi)^n\sum_{\ell=0}^n
			\frac{(-1)^{\ell}}{\ell !(n-\ell)!}\sum_{\lambda\in\Lambda}\widehat{x^{n-\ell}}(\lambda)
			\widehat{x^{\ell}}(-\lambda)\xi^n,\quad \xi\in\Bbb R.
		\end{align*}
		Furthermore, $E_\Lambda$ is an orthogonal basis of $L^2(\mu)$ if and only if
		\begin{align}\label{(2.9)}
			\sum_{\ell=1}^{n-1}\frac{(-1)^{\ell}}{\ell !(n-\ell)!}\sum_{\lambda\in\Lambda}\widehat{x^{n-\ell}}(\lambda)
			\widehat{x^{\ell}}(-\lambda)
			+\frac{1+(-1)^n}{n!}\widehat{x^n}(0)=0,\;\;\;n\geq 2,
		\end{align}
		and here it is used that $\widehat{x^0}(\lambda)=0$ if $\lambda\in\Lambda\setminus\{0\}$.
	\end{thm}
	\par
	Equation \eqref{(2.9)} holds if and only if all three of the following identities hold:
	\begin{align}\label{(2.10)}
		&\sum_{\lambda\in\Lambda}|\int xe^{i2\pi \lambda x}d\mu(x)|^2=\int x^2d\mu(x),
	\end{align}
	and
	\begin{align*}
		&\sum_{\ell=1}^k\frac{(-1)^{\ell}}{\ell !(2k+1-\ell)!}\sum_{\lambda\in\Lambda}{\rm Im}\big(\widehat{x^{2k+1-\ell}}
		(\lambda)\widehat{x^{\ell}}(-\lambda)\big)=0, \;\;k\geq 1; \\
		& \sum_{\ell=1}^{k-1}\frac{(-1)^{\ell-1}}{\ell !(2k-\ell)!}\sum_{\lambda\in\Lambda}{\rm Re}\big(\widehat{x^{2k-\ell}}
		(\lambda)\widehat{x^{\ell}}(-\lambda)\big)=\frac {(-1)^k}{2(k!)^2}\sum_{\lambda\in\Lambda}|\widehat{x^k}(\lambda)|^2
		+\frac{\widehat{x^{2k}}(0)}{(2k)!},\;k\geq 2.
	\end{align*}
	Thus, if any one of these identities fails, then $\Lambda$ is not a spectrum of $\mu$.
	
	\medskip
	
	We apply \eqref{(2.10)} to the one-fourth Cantor measure.
	
	\begin{pro}\label{pro2.5}
		Let $\mu$ be the standard one-fourth Cantor measure and set
		$\Lambda=\{0\}\cup\{4^n:n\geq0\}$. Then $\Lambda$ is an orthogonal set
		for $\mu$ but not a spectrum.
	\end{pro}
	
	\begin{proof}
		The identity $\hat\mu(\xi)=\frac12(1+e^{i\pi\xi})\hat{\mu}(\xi/4)$ gives $\hat\mu(4^m(2k+1))=0$ for $m\geq0$ and $k\in\mathbb Z$,
		so $\Lambda$ is an orthogonal set for $\mu$. Differentiating and iterating this identity yields
		$\widehat{x}(4^n)=-4^{-n-1}\hat\mu(1/4)$ for $n\geq0$. By self-similarity, $\widehat{x}(0)=1/3$ and $\widehat{x^2}(0)=8/45$. Since $|\hat\mu(1/4)|\leq\cos(\pi/8)<1$,
		$$
		\sum_{\lambda\in\Lambda}|\widehat{x}(\lambda)|^2
		=\frac19+\frac{|\hat\mu(1/4)|^2}{15}
		<\frac8{45}=\widehat{x^2}(0).
		$$
		Thus \eqref{(2.10)} fails, and $\Lambda$ is not a spectrum.
	\end{proof}
	
	\section {The non-uniform criterion condition for infinite convolutions}\label{section3}
	
	In this section, we establish the {\it non-uniform criterion condition} for infinite convolutions (Theorem \ref{thm1.6}), which permits the lower bounds for the moduli of the tail Fourier transforms to tend to zero.  We then give a preliminary application of this condition (Corollary \ref{cor1.8}) and  show that  it is strictly weaker than the {\it equi-positive condition} (Theorem \ref{thm1.11}).

	\begin{proof}[Proof of Theorem \ref{thm1.6}]
		Choose the spectral pairs
		$(\mu_{m_j},\Lambda_{m_j})$, the radius $\delta$, and the sequences
		$\{\kappa_j\}$ and $\{\sigma_j\}$ in Definition \ref{def1.4}.
		Set
		$\Lambda=\cup_{j=1}^{\infty}\Lambda_{m_j}$.
		The nesting of the spectra and the factorization
		$\hat\mu_{\{A_n\}}=\hat\mu_n\,\hat\mu_{>n}$ imply that $\Lambda$
		is an orthogonal set for $\mu_{\{A_n\}}$.
		If $\Lambda$ is not a spectrum of $\mu_{\{A_n\}}$, then Theorem \ref{thmA} and
		Theorem \ref{thm1.3} $(ii)$ yield a point $\xi_0\in B(0,\delta)$ with $Q_\Lambda(\xi_0)<1$.
Choose $\varepsilon>0$ such that $Q_{\Lambda}(\xi_0)<e^{-2\varepsilon}$.
		It follows from \eqref{(1.7)} that
		\begin{align}\label{(3.1)}
			\sum_{\lambda\in \Lambda_{m_{j-1}}}|\hat\mu_{m_j}(\xi_0+\lambda)|^2\leq e^{\varepsilon}
			\sum_{\lambda\in \Lambda_{m_{j-1}}}|\hat\mu_{\{A_n\}}(\xi_0+\lambda)|^2\leq e^{\varepsilon}Q_{\Lambda}(\xi_0)<1,\;\; j\gtrsim1.
		\end{align}
		Put $S_j=S_{m_j,m_{j-1}}(\kappa_j)$ and
		$R_j=R_{m_j,m_{j-1}}(\kappa_j)$. By the definition of $S_j$ and \eqref{(1.8)},
		\begin{align*}
			Q_{\Lambda_{m_j}}(\xi_0)-Q_{\Lambda_{m_{j-1}}}(\xi_0)\ge\kappa_j
			\sum_{\lambda\in S_j}|\hat\mu_{m_j}|^2\geq \frac {\kappa_j}2 \sum_{\lambda\in S_j}|\hat\mu_{m_j}|^2+\frac {\kappa_j\sigma_j}2\sum_{\lambda\in R_j}|\hat\mu_{m_j}|^2.
		\end{align*}
		Let $\tau_j=\frac12\kappa_j\sigma_j$. The partition of $\Lambda_{m_j}\setminus\Lambda_{m_{j-1}}$ into
		$S_j$ and $R_j$ gives
		\begin{align*}
			Q_{\Lambda_{m_j}}(\xi_0)-Q_{\Lambda_{m_{j-1}}}(\xi_0)\geq \tau_j\sum_{\lambda\in \Lambda_{m_j}
				\setminus \Lambda_{m_{j-1}}}|\hat\mu_{m_j}(\xi_0+\lambda)|^2.
		\end{align*}
		Applying Theorem \ref{thmA} $(ii)$ to $(\mu_{m_j},\Lambda_{m_j})$ and using \eqref{(3.1)}, we obtain
		\begin{align*}
			Q_{\Lambda_{m_j}}(\xi_0)- Q_{\Lambda_{m_{j-1}}}(\xi_0)&\geq \tau_j(1-\sum_{\lambda\in \Lambda_{m_{j-1}}}
			|\hat\mu_{m_j}(\xi_0+\lambda)|^2)
			\geq \tau_j(1-e^{\varepsilon}Q_{\Lambda}(\xi_0)),\;\; j\gtrsim1.
		\end{align*}
		Summing over $j$ contradicts $Q_{\Lambda_{m_j}}(\xi_0)\leq1$, since $\sum_j\tau_j=\infty$.
	\end{proof}

	\medskip
	Suppose that $\{p_n^{-1}D_n, L_n\}$
	is a compatible pair for each $n$.  Define
	\begin{align*}
		\textbf{D}_{n,m}=\sum_{k=n}^{m-1} p_m\cdots p_{k+1}D_k+D_m
		\quad\text{and}\quad
		\mathbf L_{n,m}=L_n+\sum_{k=n+1}^m p_n^T\cdots p_{k-1}^T L_k,
	\end{align*}
	where $p^T$ is the transpose of  $p$.
	Given $\{m_j\}\subset\mathbb N$ with $m_0=0$, we define
	$\textbf{P}_{m_j}=p_{m_j}\cdots p_{m_{j-1}+1}$ for $j\geq1$.
	By \cite[Lemma 2.5 $(iv)$]{Li-Miao-Wang-2024}, $\{\textbf{P}_{m_j}^{-1}\textbf{D}_{m_{j-1}+1,m_j}, \textbf{L}_{m_{j-1}+1,m_j}\}$ is also a compatible pair.
	From \cite[Lemma 2.5 $(i)$ and $(iii)$]{Li-Miao-Wang-2024},  we can assume
	\begin{align}\label{(3.2)}
		0\in L_n,\quad x_{j,\ell}:=(\textbf{P}^T_{m_j})^{-1}\ell\in [0,1)^d, \quad \forall\; \ell\in \textbf{L}_{m_{j-1}+1,m_j}.
	\end{align}

	We construct nested finite spectra for the proofs of Theorems \ref{thm3.3} and \ref{thm1.11}.

	\begin{lemma}\label{lem3.1}
		With the notation above, suppose that for each $n\ge 1$, $p_n\in M_d(\mathbb{Z})$ and $D_n,L_n$ are finite subsets of
		$\mathbb{Z}^d$ such that $\{p_n^{-1}D_n,L_n\}$ is a compatible pair
		with $0\in L_n$, and that $\{m_j\}$ is an infinite subsequence of $\Bbb N^+$, and that
		$\{u_{j,\ell}\}_{j\geq 1, \ell\in Y_j}\subset \mathbb{Z}^d$ where $Y_j=\mathbf{L}_{m_{j-1}+1,m_j}\;(m_0=0),\;u_{j,0}\equiv 0$. Put  $\Lambda_{m_1}=\{P_{m_1}^{T}(x_{1,\ell}+u_{1,\ell}): \ell\in\mathbf{L}_{1,m_1}\}$ and
		\begin{align*}
			\Lambda_{m_{j+1}}=\Lambda_{m_j}  +\{P_{m_{j+1}}^{T}(x_{j+1,\ell}+u_{j+1,\ell}):   \ell\in\mathbf{L}_{m_j+1,m_{j+1}}\},\;\;j\geq 1.
		\end{align*}
		Then $(\mu_{m_j},\Lambda_{m_j})$ is a spectral pair and
		$0\in\Lambda_{m_j}\subseteq\Lambda_{m_{j+1}}\subset\mathbb{Z}^d$ for $j\ge 1$.
	\end{lemma}
	
	\begin{proof}
		For each $j\geq 1, \{\textbf{P}_{m_j}^{-1}\textbf{D}_{m_{j-1}+1,m_j}, \textbf{L}_{m_{j-1}+1,m_j}\}$  is a compatible pair. It follows from \cite[Lemma 2.5 $(iii)$ and $(iv)$]{Li-Miao-Wang-2024} and  \cite[Lemma 4.1]{Dutkay-H-Lai} that $(\mu_{m_j}, \Lambda_{m_j})$ is a spectral pair for $j\geq1$. Since $0\in L_n$, we have $0\in \mathbf{L}_{n,m}$.
		Note that $x_{j,0}=u_{j,0}=0$. Taking $\ell=0$ in the definition of $\Lambda_{m_1}$ and in the recursion gives $0\in\Lambda_{m_1}$ and $\Lambda_{m_j}\subseteq\Lambda_{m_{j+1}}$, respectively. By \eqref{(3.2)}, every element of $\Lambda_{m_1}$ has the form $\ell+P_{m_1}^{T}u_{1,\ell}$ and hence lies in $\mathbb Z^d$. The recursion adds only integer vectors, so $\Lambda_{m_j}\subset\mathbb Z^d$ for all $j\ge1$.
	\end{proof}
	
	The next lemma gives a Lipschitz estimate for Fourier transforms \cite[Lemma 2.2]{An-Fu-Lai}.
	
	\begin{lemma}\label{lem3.2}
		Let $\mu$ be a  probability measure on $\Bbb R^d$ supported in the closed ball $\overline{B}(0,r)$. Then
		\begin{align*}
			|\hat\mu(\xi_1)-\hat\mu(\xi_2)|\leq 2\pi r|\xi_1-\xi_2|, \quad\forall \;\xi_1,\;\xi_2\in\mathbb{R}^d.
		\end{align*}
	\end{lemma}

	We now apply Corollary \ref{cor1.7} to obtain a spectrality criterion that will be used to prove Corollary \ref{cor1.8}. We write
	\begin{align}\label{(3.3)}
		\nu_{>j}=\mu_{\{p^{-1}_{j+1}\cdots p^{-1}_{j+n}D_{j+n}\}} \quad \text{and}\quad S_j=\max\{|x|:x\in\supp\nu_{>j}\},
	\end{align}
	where $\supp \nu_{>j}=\sum_{n=1}^{\infty}\{p_{j+1}^{-1}\cdots p_{j+n}^{-1}d:d\in D_{j+n}\}$.
	
	\begin{thm}\label{thm3.3}
		Let $p_n\in \Bbb Z\setminus\{0,\pm 1\}$ and $D_n\subset \Bbb Z$ such that $\{P_n^{-1}D_n\}$ satisfies \eqref{(1.6)}, and let $\mu_{\{P_n^{-1}D_n\}}$ be
		defined by \eqref{(1.5)}. If $\{p_n^{-1}D_n, L_n\}$ is a compatible pair for some $L_n\subset \Bbb Z$, and if there exist an infinite set $\mathcal I\subseteq\mathbb N$
		and sequences $\{\varepsilon_n\}_{n\in\mathcal I}\subset(0,1)$ and
		$\{M_n\}_{n\in\mathcal I}\subset \Bbb Z^+$ with
		\begin{align}\label{(3.4)}
			b_n:=\frac{\varepsilon_n}{\log(M_n/\varepsilon_n)}
			\downarrow\quad\text{and}\quad \sum_{n\in\mathcal I}b_n=\infty,
		\end{align}
		such that $S_n\lesssim\varepsilon_n^{-\alpha}$ for some $\alpha>0$ and all
		$n\in\mathcal I$, and that for $n\in\mathcal I$ and $x\in[0,1)$,
		there is an integer $l_{n,x}$ with $|l_{n,x}|\le M_n-1$ satisfying
		\begin{align}\label{(3.5)}
			|\hat\nu_{>n}(x+l_{n,x})|^2\ge\varepsilon_n,
		\end{align}
		where $l_{n,0}=0$, then $\mu_{\{P_n^{-1}D_n\}}$ is a spectral measure with a spectrum in $\Bbb Z$.
	\end{thm}
	
	\begin{proof}
		If $\varepsilon_n\ge c_0>0$ for infinitely many $n\in \mathcal I$, then
		$S_n\lesssim c_0^{-\alpha}$ holds for all such $n$. Hence there is an infinite subset $\mathcal I_1$ of $\mathcal I$ such that all support sets of $\nu_{>n}\;(n\in \mathcal I_1)$ are located within a common compact set. It follows from \eqref{(3.5)} and Theorem \ref{thmC} that
		$\mu_{\{P_n^{-1}D_n\}}$  is a spectral measure with a spectrum in $\Bbb Z$.
		\par
		Now we assume  $\varepsilon_n\to0$ along $\mathcal I$. After discarding finitely many indices, we have
		$\varepsilon_n\le e^{-1}$ for all $n\in \mathcal I$, and hence $b_n\le\varepsilon_n$.
		\par
		Our first goal is to find $\{m_k\}_{k=1}^\infty \subset \mathcal I$ and $\Lambda_{m_k}$ such that $(\mu_{m_k},\Lambda_{m_k})$ is a spectral pair with
		$0\in\Lambda_{m_k}\subseteq\Lambda_{m_{k+1}}\subset\mathbb Z$ for $k\geq 1$, and that for each $m_k$, the immediately following $m_{k+1}$ is the smallest integer in $\mathcal I\cap(m_k,\infty)$
		satisfying
		\begin{align}\label{(3.6)}
			\frac{3M_{m_k}}{|p_j\cdots p_{m_k+1}|}
			<\frac{\sqrt{\varepsilon_j}}{4\pi(S_j+1)}\quad\text{with}\quad j=m_{k+1}.
		\end{align}
		We take $m_1=\min \mathcal I$ and $\Lambda_{m_1}=\{P_{m_1}(x_{1,\ell}+l_{m_1,x_{1,\ell}}):
		\ell\in\mathbf L_{1,m_1}\}$, where $x_{1,\ell}$ and $l_{m_1,\;x_{1,\ell}}$ are defined by \eqref{(3.2)} and \eqref{(3.5)} respectively.
		By Lemma \ref{lem3.1},
		$(\mu_{m_1},\Lambda_{m_1})$ is a spectral pair with
		$0\in\Lambda_{m_1}\subset\mathbb Z$. For this $m_1$, we conclude that there exists the smallest integer $m_2\in \mathcal I\cap (m_1,\infty)$ satisfying \eqref{(3.6)} with $k=1$. If not, then the opposite inequality in \eqref{(3.6)} holds for all $j\in\mathcal I\cap (m_1,\infty)$.
		Using $|p_n|\geq 2$ and $S_j\lesssim\varepsilon_j^{-\alpha}$, we obtain
		\begin{align*}
			b_j\leq\varepsilon_{j}\lesssim M_{m_1}^{2/(1+2\alpha)}\eta^{j-m_1},\quad j\in
			\mathcal I\cap (m_1,\infty),
		\end{align*}
		where $\eta=2^{-2/(1+2\alpha)}$. Summing over $j\in\mathcal I\cap(m_1,\infty)$ gives
		$\sum_{j\in\mathcal I}b_j<\infty$, contradicting \eqref{(3.4)}. Thus, there must exist an integer $m_2\in\mathcal I\cap(m_1,\infty)$ satisfying \eqref{(3.6)} with $j=m_2$. Similarly, we can construct $m_{k+1}\in \mathcal I\cap(m_k,\infty)\;(k\geq 2)$ that satisfies \eqref{(3.6)} with $j=m_{k+1}$. Since $\Lambda_{m_1}$ and $\{m_k\}$ have already been constructed,
		we define recursively
		\begin{align*}
			\Lambda_{m_{k+1}}=\Lambda_{m_k}+\{P_{m_{k+1}}(x_{k+1,\ell}+
			l_{m_{k+1},\;x_{k+1,\ell}}):\ell\in \mathbf{L}_{m_k+1,m_{k+1}}\},\;\;k\geq 1,
		\end{align*}
		where $x_{k+1,\ell}$ and $l_{m_{k+1},\;x_{k+1,\ell}}$ are defined by \eqref{(3.2)} and \eqref{(3.5)} respectively.
		By Lemma \ref{lem3.1}, $(\mu_{m_{k+1}},\Lambda_{m_{k+1}})$ is a spectral pair with
		$0\in\Lambda_{m_k}\subseteq\Lambda_{m_{k+1}}\subset\mathbb Z$.
		\par
		Our next goal is to verify \eqref{(1.7)} and \eqref{(1.9)} for the above $(\mu_{m_k}, \Lambda_{m_k})$.
		Based on the above construction, every $\lambda\in\Lambda_{m_k}$ has a unique representation
		$$
		\lambda=\sum_{j=1}^{k}P_{m_j}(x_{j,\ell_j}+l_{m_j,x_{j,\ell_j}}).
		$$
		From the definition of $x_{j,\ell_j}$ and $l_{m_j, x_{j,\ell_j}}$ in \eqref{(3.2)} and \eqref{(3.5)}, we have that the modulus of the $j$-th term of $\lambda$ above is $\leq |P_{m_j}|M_{m_j}$, which in turn is at most
		$\tfrac{1}{12\pi}|P_{m_{j+1}}|$ by \eqref{(3.6)}, since
		$S_{m_{j+1}}\ge0$ and $\varepsilon_{m_{j+1}}<1$. It follows from $|P_{m_j}||P_{m_k}^{-1}|\leq 2^{-(m_k-m_j)}$ and $M_{m_k}\geq 1$ that for $|\xi|\leq 1$,
		$$
		|P_{m_{k+1}}^{-1}||\xi+\lambda|\leq |P_{m_{k+1}}^{-1}|\big(1+\frac 1{12\pi}\sum_{j=1}^{k-1}|P_{m_{j+1}}|+|P_{m_k}|M_{m_k}\big)<
		2|P_{m_{k+1}}^{-1}||P_{m_k}|M_{m_k}.
		$$
		For $|\xi|\leq 1$, $\lambda\in\Lambda_{m_k}$ and $y\in\Bbb R$, by \eqref{(3.6)} and Lemma \ref{lem3.2}, we have
		\begin{align}\label{(3.7)}
			|\hat{\nu}_{>m_{k+1}}(P_{m_{k+1}}^{-1}(\xi+\lambda)+y)-
			\hat{\nu}_{>m_{k+1}}(y)|
			\leq 3^{-1}\sqrt{\varepsilon_{m_{k+1}}}.
		\end{align}
		Note that $\hat{\mu}_{>n}(\xi)=\hat{\nu}_{>n}
		(P_{n}^{-1}\xi)$. Taking $y=0$ in \eqref{(3.7)} and using $\varepsilon_{m_{k+1}}\to0$ gives \eqref{(1.7)} for $\delta=1$. It remains to verify \eqref{(1.9)}.  Let $\lambda\in\Lambda_{m_{k+1}}$. We write $\lambda=\lambda'+P_{m_{k+1}}y_0$, where $\lambda'\in\Lambda_{m_k}$ and $y_0=x_{k+1,\ell}+l_{m_{k+1}, x_{k+1,\ell}}$. Taking  $(\lambda,y)=(\lambda',y_0)$  in \eqref{(3.7)} and using the triangle inequality, we obtain
		$$
		|\hat{\nu}_{>m_{k+1}}(P_{m_{k+1}}^{-1}(\xi+\lambda))|\geq  |\hat{\nu}_{>m_{k+1}}(y_0)|- 3^{-1}\sqrt{\varepsilon_{m_{k+1}}}\geq 2^{-1}\sqrt{\varepsilon_{m_{k+1}}},
		$$
		where the last inequality holds by \eqref{(3.5)}.
		The inequality in \eqref{(1.9)} follows  with $\kappa_{k+1}=4^{-1}\varepsilon_{m_{k+1}}$ and $\delta=1$.
		Below we prove that the series in \eqref{(1.9)} diverges to infinity, i.e., $\sum_k\varepsilon_{m_k}=\infty$. It suffices to establish the following two estimates \eqref{(3.8)}-\eqref{(3.9)}\;(will be
		proven later):
		\begin{align}\label{(3.8)}
			\sum_{\substack{n\in\mathcal I\cap [m_k,m_{k+1})}}\frac{\varepsilon_n}{\gamma_n} \lesssim\varepsilon_{m_k},\quad k\geq 1,
		\end{align}
		and
		\begin{align}\label{(3.9)}
			\sum_{n\in\mathcal I} \frac{\varepsilon_{n}}{\gamma_{n}}\gtrsim \sum_{n\in\mathcal I} b_n=\infty\;(\text{see}\;\eqref{(3.4)}),
		\end{align}
		where $\gamma_{n}:=\lfloor\log_2M_{n}-(1+\alpha)
		\log_2\varepsilon_{n}\rfloor+1$ for $n\in\mathcal I$.
		Clearly, there exists  $c>0$ such that $\gamma_{n}\leq c\log (M_{n}/\varepsilon_{n})$ for all $n\in\mathcal I$, and then \eqref{(3.9)} follows from  \eqref{(3.4)}. To prove \eqref{(3.8)}, write $m_k^*:=\max\{n\in\mathcal I: n\leq m_k+\gamma_{m_k}\}$. We divide the summation range $\mathcal I\cap [m_k,m_{k+1})$ in \eqref{(3.8)} into two parts $\mathcal I\cap [m_k,m_k^*]$ and $\mathcal I\cap (m_k^*, m_{k+1})$. For $n\in\mathcal I\cap [m_k, m_k^*]$, by $\gamma_n\geq\log(M_n/\varepsilon_n)$ and the monotonicity of $b_n$, we have
		${\varepsilon_n}{\gamma^{-1}_n}\leq b_n\leq b_{m_k}$. Since the number of such $n$ is at most $\gamma_{m_k}+1$,
		\begin{align}\label{(3.10)}
			\sum_{\substack{n\in\mathcal I\cap [m_k,m_{k}^*]}}\frac{\varepsilon_n}{\gamma_n}
			\leq(\gamma_{m_k}+1)\,b_{m_k}\;\lesssim\;\varepsilon_{m_k}\;
			(\text{see}\;\eqref{(3.4)}).
		\end{align}
		For $n\in\mathcal I\cap (m_k^*, m_{k+1})$ (if such an $n$ exists), we get that $n-m_k>\gamma_{m_k}$, and \eqref{(3.6)} fails at $j=n$ by the minimality of $m_{k+1}$, i.e.,
		$$
		\frac{3M_{m_k}}{|p_n\cdots p_{m_k+1}|}\geq\frac{\sqrt{\varepsilon_n}}{4\pi(S_n+1)}\gtrsim \varepsilon_n^{\alpha+\frac12},
		$$
		since $S_n\leq C \varepsilon_{n}^{-\alpha}$. This yields $\varepsilon_n\lesssim (2^{m_k-n}M_{m_k})^{2/(1+2\alpha)}$ since $|p_j|\geq2$. From the definition of $\gamma_{m_k}$, we have $M_{m_k}\leq 2^{\gamma_{m_k}+1}\varepsilon_{m_k}^{1+\alpha}$. Substitute this into the previous inequality, we have $\varepsilon_n\lesssim \varepsilon_{m_k}\eta^{\,n-m_k-\gamma_{m_k}}$, where $\eta=2^{-2/(1+2\alpha)}$. By $\gamma_n\geq 1$,
		\begin{align*}
			\sum_{\substack{n\in\mathcal I\cap (m_k^*,\; m_{k+1})}} \frac{\varepsilon_n}{\gamma_n}\;\leq
			\;\sum_{\substack{n\in\mathcal I\cap (m_k^*,\; m_{k+1})}}\varepsilon_n
			\;\lesssim\; \varepsilon_{m_k}\sum_{j=0}^{\infty}\eta^j\;\lesssim\; \varepsilon_{m_k}.
		\end{align*}
		Combining this estimate with \eqref{(3.10)} yields \eqref{(3.8)}.
		\par
		By Corollary \ref{cor1.7},  $\Lambda=\cup_{k=1}^\infty\Lambda_{m_k}$ is a spectrum of $\mu_{\{P_n^{-1}D_n\}}$.
	\end{proof}
	
	We now turn to the proof of Corollary \ref{cor1.8}.
	
	\begin{proof}[Proof of Corollary \ref{cor1.8}]
		We only need to verify that $\mu_{\{P_n^{-1}D_n\}}$ here satisfies the conditions of Theorem \ref{thm3.3}. For this purpose, we first estimate the lower bound of
		$|\hat{\nu}_{>n}(\xi)|$ for $|\xi|\leq 1$ and $n\gtrsim 1$. It is well known that $|\hat{\nu}_{>n}(\xi)|$ can be expressed as an infinite product. To estimate its lower bound, we skillfully divide it into the first $m_n$-term product and the tail infinite product:
		\begin{align}\label{(3.11)}
			|\hat{\nu}_{>n}(\xi)|=\prod_{j=1}^{m_n}|\hat{\delta}_{D_{n+j}}
			(\xi p_{n+1}^{-1}\cdots p_{n+j}^{-1})||\hat{\nu}_{>n+m_n}
			(\xi p_{n+1}^{-1}\cdots p_{n+m_n}^{-1})|,
		\end{align}
		where $m_n:=\lceil \alpha\log_2 n\rceil+q$, and $q$ is a positive integer to be chosen.
		Since $\max\{|p_n^{-1}d|:d\in D_n\}\lesssim  n^\alpha$, we have
		$\{P_n^{-1}D_n\}$ satisfies \eqref{(1.6)}, and
		\begin{align}\label{(3.12)}
			S_j\lesssim \sum_{n=1}^{\infty}\frac{(j+n)^{\alpha}}{2^n}\lesssim j^{\alpha},
		\end{align}
		where $S_j$ is defined by \eqref{(3.3)}. Hence we can choose $q$ sufficiently large so that
		\begin{align}\label{(3.13)}
			2^{-m_n}S_{n+m_n}<1/(4\pi),\quad  n\gtrsim 1.
		\end{align}
		Let $A_n=\{d\in D_n:|p_n^{-1}d|\geq \gamma_{\alpha}\}$.
		By \eqref{(1.10)}, $\delta_{D_n}(A_n)\leq 2\gamma_{\alpha}$ for $n\gtrsim 1$.
		Put $t=\xi p_{n+1}^{-1}\cdots p_{n+j}^{-1}$, where $|\xi|\leq 1$.
		By $|p_k|\geq 2$, we obtain $|tx|<\gamma_\alpha 2^{1-j}$ for $x\in D_{n+j}\setminus A_{n+j}$.
		Now we estimate the upper bound of $|\hat{\delta}_{D_{n+j}}(t)-1|$. By dividing the integration region here into two parts: $D_{n+j}\setminus A_{n+j}$ and $A_{n+j}$, and using the above estimation, we can prove that $2\pi\gamma_\alpha 2^{1-j}+4\gamma_\alpha$ is its a upper bound. This implies
		$$
		|\hat{\delta}_{D_{n+j}}(t)|\geq 1-(2\pi+4)\gamma_\alpha:=\eta>0,\;\;j\geq 1,\;\;n\gtrsim 1.
		$$
		By Lemma \ref{lem3.2} and \eqref{(3.13)},
		\begin{align*}
			|\hat{\nu}_{>n+m_n}(\xi p_{n+1}^{-1}\cdots p_{n+m_n}^{-1})|\geq 1-2\pi 2^{-m_n}S_{n+m_n}> 2^{-1},\;\; n\gtrsim 1.
		\end{align*}
		Combining the two lower bound estimates above with \eqref{(3.11)},  we can choose a positive integer $N$ such that
		\begin{align}\label{(3.14)}
			|\hat{\nu}_{>n}(\xi)|\geq 2^{-1}\eta^{m_n} \geq 2^{-1}\eta^{q+1}n^{-1/2},\;\;\;|\xi|\leq 1,\;\;n>N,
		\end{align}
		where we have used $\eta>1-16\gamma_{\alpha}=2^{-1/(2\alpha)}$.
		\par
		We take $\mathcal I=\{k\in\Bbb N: k> N\}$, $M_{n}=1,\;\varepsilon_n=\frac 14\eta^{2q+2}n^{-1}$. Then $S_n \lesssim \varepsilon_n^{-\alpha}$ (see \eqref{(3.12)}), and
		$$
		b_n=\frac{\varepsilon_n}{\log(1/\varepsilon_n)}=\frac 14\;\frac{\eta^{2q+2}}{n\log(4\eta^{-2q-2})+n\log n} \downarrow \;\;\text{and}\;\;\sum_{n\in\mathcal I} b_n=\infty.
		$$
		Squaring \eqref{(3.14)} gives \eqref{(3.5)} with $l_{n,x}=0$
		for $n\in\mathcal I$ and $x\in[0,1)$. Hence, Corollary \ref{cor1.8} follows from Theorem \ref{thm3.3}.
	\end{proof}
	
	Here, we present a direct example for  Corollary \ref{cor1.8}.
	
	\begin{ex}\label{ex3.4}
		For any $\alpha>0$, let $q$ be an odd integer with $\gamma_\alpha |q|\geq1$, where $\gamma_\alpha$ is defined in Corollary
		\ref{cor1.8}. Let $p_n=q(m+1+n)$ and $D_n=\{\lfloor n^\alpha\rfloor p_n\}\cup(\{j\}_{j=-m}^m\setminus \{0\})$,
		where $m={(|q|-1)}/2$. Then $\mu_{\{P_n^{-1}D_n\}}$
		is a spectral measure with a spectrum in $\Bbb Z$.
	\end{ex}
	
	\begin{proof}
		It is easy to check that $\{p_n^{-1}D_n,(m+1+n)\{0,1,\ldots,|q|-1\}\}$  is a compatible pair and $\max\{|p_n^{-1}d|:d\in D_n\}=\lfloor n^\alpha\rfloor$. Since
		$ m{|p_n|}^{-1}<{|q|}^{-1}\leq \gamma_\alpha$, we deduce
		\begin{align*}
			{\#\{x\in p_n^{-1}D_n:|x|\geq \gamma_{\alpha}\}}({\#D_n})^{-1}= {|q|}^{-1}\leq \gamma_\alpha.
		\end{align*}
		By Corollary \ref{cor1.8}, $\mu_{\{P_n^{-1}D_n\}}$
		is a spectral measure with a spectrum in $\Bbb Z$.
	\end{proof}
	
	We end this section by proving Theorem \ref{thm1.11}.

	\begin{proof}[Proof of Theorem \ref{thm1.11}]
		The {\it equi-positive condition} yields a subsequence $\{\nu_{>n_j}\}_{j=1}^{\infty}$ that satisfies  \eqref{(1.11)}.  By Remark \ref{Re1.5}, we only need to construct a sequence of spectral pairs $(\mu_{m_k}, \Lambda_{m_k})$ with $\{m_k\}\subset\{n_j\}$ satisfying the assumption of  Corollary \ref{cor1.7}.
		\par
		We take $m_1=n_1$ and $\Lambda_{m_1}=\{P_{m_1}^T(x_{1,\ell}+k_{x_{1,\ell},\nu_{>m_1}}):
		\ell\in \textbf{L}_{1,m_1}\}$, where $x_{1,\ell}$ and $k_{x_{1,\ell},\nu_{>m_1}}$ are given by \eqref{(3.2)} and \eqref{(1.11)} respectively. Since $0\in L_n$, we have $0\in \textbf{L}_{n,m}$, and hence $x_{1,0}=0$ by \eqref{(3.2)}, which implies $0\in\Lambda_{m_1}$ by \eqref{(1.11)}. It follows from Lemma \ref{lem3.1} that$(\mu_{m_1},\Lambda_{m_1})$ is a spectral pair. Suppose that $\Lambda_{m_k}$ has already been constructed with $0\in\Lambda_{m_k}$, and satisfies that $(\mu_{m_k}, \Lambda_{m_k})$ is a spectral pair. Put $C_{k}=1+\max \{|\lambda|: \lambda\in\Lambda_{m_{k}}\}$.
		According to the definition of the {\it equi-positive condition}, all $\supp\nu_{>n_j}$ are contained in a common compact set, and hence the sequence $\{S_{n_j}\}$ defined by \eqref{(3.3)} is uniformly bounded. Since $\|p^{-1}_n\|\leq r$, we obtain
		$h_{n_j}:=\|P_{n_j}^{-1}\|\cdot S_{n_j}\to 0$. The identity $\supp\mu_{>n}=P_n^{-1}\supp\nu_{>n}$ gives
		$\supp\mu_{>n_j}\subseteq\overline B(0,h_{n_j})$. Let $\varepsilon>0$ be given in Definition \ref{def1.9}.
		We choose $m_{k+1}\in\{n_j\}\cap(m_k,\infty)$ such that
		\begin{align*}
			2\pi h_{m_{k+1}}C_{k}\leq\min\{2^{-1}\varepsilon,(k+1)^{-1}\}.
		\end{align*}
		Define
		\begin{align*}
			\Lambda_{m_{k+1}}=\Lambda_{m_k}+\{P_{m_{k+1}}^T(x_{k+1,\ell}+
			k_{x_{k+1,\ell},\nu_{>m_{k+1}}}):\ell\in \textbf{L}_{m_k+1,m_{k+1}}\},
		\end{align*}
		where $x_{k+1,\ell},\;k_{x_{k+1,\ell},\nu_{>m_{k+1}}}$ are given in \eqref{(3.2)} and \eqref{(1.11)} respectively.
		By Lemma \ref{lem3.1}, we obtain $(\mu_{m_{k+1}},\Lambda_{m_{k+1}})$ is a spectral pair with
		$0\in\Lambda_{m_k}\subseteq\Lambda_{m_{k+1}}\subset\Bbb Z^d$.
		\par
		Below we prove that $(\mu_{m_k}, \Lambda_{m_k})$ satisfies \eqref{(1.7)} and \eqref{(1.9)}. For $\lambda\in\Lambda_{m_{k+1}}$, from above, we can write
		$\lambda=\lambda'+P_{m_{k+1}}^T(x_{k+1,\ell}+k_{x_{k+1,\ell}, \nu_{>m_{k+1}}})$, where $\lambda'\in\Lambda_{m_k}$ and $\ell\in \textbf{L}_{m_k+1,m_{k+1}}$.
		Since $\hat\mu_{>n}(P_{n}^T\zeta)=\hat\nu_{>n}(\zeta)$, by Lemma \ref{lem3.2} and \eqref{(1.11)}, we deduce
		$$
		|\hat\mu_{>m_{k+1}}(\xi+\lambda)|\geq |\hat\nu_{>m_{k+1}}(x_{k+1,\ell}+k_{x_{k+1,\ell},\nu_{>m_{k+1}}})|
		-2\pi h_{m_{k+1}}C_{k}\geq2^{-1}\varepsilon
		$$
		for $|\xi|\leq 1$. The same estimate gives $|\hat\mu_{>m_{k+1}}(\xi+\lambda')-1|\leq(k+1)^{-1}$. Thus \eqref{(1.7)} and \eqref{(1.9)} follow with
		$\delta=1$ and $\kappa_j\equiv 4^{-1}\varepsilon^2$.
		
		\medskip
		
		For the converse, take $p_n=3$ and $D_n=\{0,2,4\}$. It follows from \cite[Theorem 2.1]{LLZ} that $\mu_{\{P_n^{-1}D_n\}}$ does not satisfy the {\it equi-positive condition}. Let
		$$
		\Lambda_j=\Big\{\frac 12\sum_{k=1}^j3^{k-1}s_k: s_k\in \{0,\pm 1\}\Big\}.
		$$
		It is easy to see that $\Lambda_j$ is a spectrum of $\mu_j$. For $|\xi|<\frac 16$ and $\lambda\in\Lambda_{j}$, we have   $|\xi+\lambda|<4^{-1}\cdot{3^{j}}$, and hence
		\begin{align*}
			|\hat\mu_{>j}(\xi+\lambda)|
			=\Big|\frac{\sin(2\pi(\xi+\lambda)3^{-j})}
			{2\pi(\xi+\lambda)3^{-j}}\Big|
			\geq\frac2\pi.
		\end{align*}
		Put $m_j=j^2$. Using Lemma \ref{lem3.2}, we obtain
		\begin{align*}
			|\hat\mu_{>m_j}(\xi+\lambda)-1|
			=|\hat\nu_{>m_j}((P_{m_j}^T)^{-1}(\xi+\lambda))-1|\leq {\pi}{3^{1-2j}}
		\end{align*}
		for $|\xi|<\frac 16$ and
		$\lambda\in\Lambda_{m_{j-1}}$.
		Then \eqref{(1.7)} and \eqref{(1.9)}  follow by taking $m_j=j^2$, $\delta=6^{-1}$ and  $\kappa_j\equiv 4\pi^{-2}$. Hence $\mu_{\{P_n^{-1}D_n\}}$ satisfies the {\it non-uniform criterion condition}.
	\end{proof}

	\section{A class of spectral measures related to a conjecture}\label{section4}
	In this section, we prove Theorem \ref{thm1.13}, which disproves Conjecture \ref{conj1.12}.
	Using compatible pairs, we construct spectral measures that satisfy the no-overlap condition but whose normalized tails have no equi-positive subsequence.
	These three properties are established in Theorem \ref{thm4.3} and Lemmas \ref{lem4.4}--\ref{lem4.5}. We begin with the compatible pairs.
	\begin{lemma}\label{lem4.1}
		For $d_n,r_n\in\Bbb N^+$, let $p_n=2d_nr_n$ and
		\begin{align*}
			D_n=\{0,2,\cdots,2d_n-2\}
			\cup\{p_n+1,p_n+3,\cdots,p_n+2d_n-1\}.
		\end{align*}
		Set $L_n=r_n\{0,1,\cdots,2d_n-1\}$.
		Then $\{p_n^{-1}D_n,L_n\}$ is a compatible pair.
	\end{lemma}
	
	\begin{proof}
		A direct calculation gives
		\begin{align}\label{(4.1)}
			|\hat\delta_{D_n}(\xi)|	=\big|	\frac{\sin2\pi d_n\xi}{d_n\sin2\pi\xi}\cdot\cos(p_n+1)\pi\xi\big|, \quad \xi\notin\frac12\mathbb Z,
		\end{align}
		and $|\hat\delta_{D_n}(\xi)|=0$ for
		$\xi\in\frac12(\Bbb Z\setminus2\Bbb Z)$. This implies that $\hat\delta_{p_n^{-1}D_n}$ vanishes on $(L_n-L_n)\setminus\{0\}$, and hence $L_n$ is an orthogonal set for $\delta_{p_n^{-1}D_n}$.
		Since $\#L_n=\#\text{supp}(\delta_{p_n^{-1}D_n})$,
		$L_n$ is a spectrum of $\delta_{p_n^{-1}D_n}$.
		The lemma follows from
		\cite[Lemma 4.1]{Dutkay-H-Lai}.
	\end{proof}
	
	To establish spectrality, we also need the following Fourier estimate. Its proof is similar to that of Lemma 3.9 in \cite{LLZ}
	and is omitted.
	
	\begin{lemma}\label{lem4.2}
		For each $n\geq1$, let $p_n>1$ be an integer and
		$D_n\subset\mathbb Z$ a nonempty finite set.
		Suppose that $C:=\sup_{n\geq1}\max_{d\in D_n}\{1,|p_n^{-1}d|\}<\infty$.
		If $p_{n+1}\geq5C$, then
		\begin{align*}
			\prod_{j=2}^{\infty}
			|\hat\delta_{p_{n+1}^{-1}\cdots p_{n+j}^{-1}D_{n+j}}(\xi)|
			\geq
			\frac2\pi\cos\frac{2\pi}{5},
			\qquad |\xi|\leq1.
		\end{align*}
	\end{lemma}

	We now show that the measure in Theorem \ref{thm1.13} remains spectral when the assumption $d_n\to\infty$ is dropped.

	\begin{thm}\label{thm4.3}
		For each $n\geq1$, let $d_n\in2\Bbb N^+,\;r_n\in\{2,3,\cdots\}$ satisfy
		\begin{align*}
			\sum_{n=1}^{\infty}\frac1{r_n^2d_n}=\infty.
		\end{align*}
		Let $p_n=2d_nr_n$ and $D_n=\{0,2,\cdots,2d_n-2\}\cup\{p_n+1,p_n+3,\cdots,p_n+2d_n-1\}$.
		Then $\mu_{\{P_n^{-1}D_n\}}$ defined by \eqref{(1.5)} is a spectral measure.
	\end{thm}
	
	\begin{proof}
		Since $p_n\geq8$ and $\max\{|p_n^{-1}d|:d\in D_n\}\leq 3/2$, we have
		\begin{align*}
			\sum_{n=1}^{\infty}\max\{|d|P_n^{-1}:d\in D_n\}	\leq \frac32\sum_{n=1}^{\infty}P_{n-1}^{-1}
			\leq \frac32\sum_{n=1}^{\infty}8^{-(n-1)} =\frac{12}{7},
		\end{align*}
		where $P_0=1$. Thus \eqref{(1.6)} holds. If $\{d_n\}$ is bounded, the conclusion follows from Lemma \ref{lem4.1} and \cite[Theorem 2.1]{LLZ}. We may therefore assume that $\{d_n\}$ is unbounded, 	so $\{p_n\}$ is also unbounded.
		\par
		Set $\Lambda_n=\sum_{k=1}^{n}P_{k-1}L_k$, where $L_k$ is defined in Lemma \ref{lem4.1}.
		By Lemmas \ref{lem3.1} and \ref{lem4.1},
		$(\mu_n,\Lambda_n)$ is a spectral pair with
		$0\in\Lambda_n\subseteq\Lambda_{n+1}\subseteq\mathbb Z$.
		Since $\max L_n=p_n-r_n$, induction gives $\max\Lambda_n\leq P_n-1$.
		By Theorem \ref{thm1.6}, it suffices to construct
		a subsequence $\{\Lambda_{m_j}\}$ satisfying
		\eqref{(1.7)} and \eqref{(1.8)}.
		\par
		Fix $\delta\in(0,1/16)$. If $p_n\to\infty$, we take $m_j=j$. Otherwise, we  choose $M>\max\{112,\liminf_{n\to\infty}p_n\}$.
		Since $\{p_n\}$ is unbounded and
		$\liminf_{n\to\infty}p_n<M$, there are infinitely many
		indices $m$ such that $p_m\leq M<p_{m+1}$.
		We choose $m_j$ among these indices so that
		$m_j-m_{j-1}\to\infty$. In either case, $p_{m_j+1}>112$ for all sufficiently large $j$, and $P_{m_{j-1}}/P_{m_j}\to0$.
		\par
		The same geometric estimate gives
		$\supp\mu_{>m}\subseteq[0,12/(7P_m)]$. By Lemma \ref{lem3.2},
		\begin{align*}
			\sup_{|\xi|<\delta,\ \lambda\in\Lambda_{m_{j-1}}}|\hat{\mu}_{>m_j}(\xi+\lambda)-1|
			\leq\frac{24\pi}{7}
			\frac{P_{m_{j-1}}}{P_{m_j}}\to0
			\quad\text{as }j\to\infty,
		\end{align*}
		which proves \eqref{(1.7)}.
		\par
		We now verify \eqref{(1.8)}. Fix a sufficiently large $j$ and let $\xi\in(-\delta,\delta)$. Every $\lambda\in\Lambda_{m_j}$ has a unique representation
		$\lambda=\lambda'+P_{m_j-1}\ell$ with $\lambda'\in\Lambda_{m_j-1}$ and $\ell\in L_{m_j}$. Put
		\begin{align*}
			\tau=\frac{\xi+\lambda'}{P_{m_j-1}},
			\qquad
			\eta=\frac{\xi+\lambda}{P_{m_j}}
			=\frac{\tau+\ell}{p_{m_j}},
			\qquad
			\zeta=\frac{\eta}{p_{m_j+1}}.
		\end{align*}
		Both $\tau$ and $\eta$ lie in $(-\delta,1)$.
		By Lemma \ref{lem4.2}, the product of all but the first factor
		in the expansion of $|\hat{\mu}_{>m_j}(\xi+\lambda)|$
		is bounded below by $\frac{2}{\pi}\cos\frac{2\pi}{5}$.
		Combining this estimate with \eqref{(4.1)}, we obtain
		\begin{align*}
			|\hat{\mu}_{>m_j}(\xi+\lambda)|
			&\geq \frac{2}{\pi}\cos\frac{2\pi}{5}
			\left|\frac{\sin(2\pi d_{m_j+1}\zeta)}
			{d_{m_j+1}\sin(2\pi\zeta)}
			\cos\pi(\eta+\zeta)\right|
			\geq \frac{4}{\pi^2}\cos\frac{2\pi}{5}
			|\cos\pi(\eta+\zeta)|,
		\end{align*}
		where the last inequality follows from
		$2\pi d_{m_j+1}|\zeta|=\pi|\eta|/r_{m_j+1}\leq\pi/2$
		and the standard sine inequalities.
		If $|\ell/p_{m_j}-1/2|\geq1/7$, then $\eta+\zeta$ differs from $\ell/p_{m_j}$ by less than $1/8+1/112$ and is therefore more than $1/112$ away from $1/2$.
		Since it also lies in $(-1/8,9/8)$,
		$\cos\pi(\eta+\zeta)$ has modulus at least $\sin(\pi/112)$. Consequently,
		\begin{align}\label{(4.2)}
			|\hat\mu_{>m_j}(\xi+\lambda)|^2
			\geq
			\big(\frac4{\pi^2}\cos\frac{2\pi}{5}\sin\frac{\pi}{112}\big)^2
			=:\kappa>0,
			\qquad|\xi|<\delta.
		\end{align}
		For each $\ell\in L_{m_j}\setminus\{0\}$, write
		$\ell=p_{m_j}/2+r_{m_j}t$, where $t\in\mathbb Z$
		and $|t|\leq d_{m_j}-1$.
		We partition these indices into an outer set $\mathcal A$
		and a central set $\mathcal B$, where
		$$
		\mathcal A=\{t\in\mathbb Z:2d_{m_j}/7\leq|t|\leq d_{m_j}-1\},
		\quad
		\mathcal B=\{t\in\mathbb Z:|t|<2d_{m_j}/7\}.
		$$
		Set $\lambda(t)=\lambda'+P_{m_j-1}(p_{m_j}/2+r_{m_j}t)$. For  $t\in\mathcal A$, the last digit of $\lambda(t)$ is nonzero, so $\lambda(t)$ lies outside $\Lambda_{m_j-1}$ and  hence outside $\Lambda_{m_{j-1}}$.
		By \eqref{(4.2)},
		\begin{align}\label{(4.3)}
			\Lambda_{m_j-1}
			+P_{m_j-1}\big(\frac{p_{m_j}}2+r_{m_j}\mathcal A\big)
			\subseteq S_{m_j,m_{j-1}}(\kappa)
		\end{align}
		and
		\begin{align}\label{(4.4)}
			R_{m_j,m_{j-1}}(\kappa)
			\subseteq
			\Lambda_{m_j-1}
			+P_{m_j-1}\big(\frac{p_{m_j}}2+r_{m_j}\mathcal B\big).
		\end{align}
		We now derive finite-level Fourier estimates for the sums over $\mathcal A$ and $\mathcal B$.
		For fixed $\lambda'$, write
		$W=|\hat\mu_{m_j-1}(\xi+\lambda')|^2$ and $x=\tau+\tau/p_{m_j}.$
		Since the digits are integers, $\hat{\mu}_{m_j-1}$
		is $P_{m_j-1}$-periodic.
		By periodicity and \eqref{(4.1)}, we have
		\begin{align}\label{(4.5)}
			|\hat\mu_{m_j}(\xi+\lambda(t))|^2
			=
			W\frac{\sin^2(\pi\tau/r_{m_j})}{d_{m_j}^2}
			\frac{\sin^2\bigl(\pi(x+t/(2d_{m_j}))\bigr)}
			{\sin^2\bigl(\pi(2\tau/p_{m_j}+t/d_{m_j})\bigr)}.
		\end{align}
		To estimate the sum over $\mathcal A$ from below,
		we pair the terms corresponding to $t$ and $-t$
		for $\lceil 2d_{m_j}/7\rceil\leq t\leq d_{m_j}/2$.
		Since $d_{m_j}$ is even, there are at least
		$3d_{m_j}/14$ such pairs. For each such $t$, we have
		$\pi/7\leq\pi t/(2d_{m_j})\leq\pi/4$, and hence
		\begin{align*}
			\sin^2\big(\pi x+\frac{\pi t}{2d_{m_j}}\big)
			+
			\sin^2\big(\pi x-\frac{\pi t}{2d_{m_j}}\big)
			\geq2\sin^2\frac\pi7.
		\end{align*}
		Summing over these pairs and using
		$|\sin(\pi\tau/r_{m_j})|\geq2|\tau|/r_{m_j}$
		in \eqref{(4.5)}, we obtain	
		\begin{align}\label{(4.6)}
			\sum_{t\in\mathcal A}
			|\hat\mu_{m_j}(\xi+\lambda(t))|^2
			\geq
			\frac{a_0\tau^2}{r_{m_j}^2d_{m_j}}W,
			\qquad
			a_0:=\frac{12}{7}\sin^2\frac\pi7.
		\end{align}
		\par
		To estimate the sum over $\mathcal B$ from above,
		we first consider the case $t=0$. The standard sine inequalities give
		$|\sin(\pi x)/\sin(2\pi\tau/p_{m_j})|\leq9\pi p_{m_j}/32.$ For nonzero $t\in\mathcal{B}$, the absolute value of
		$2\tau/p_{m_j}+t/d_{m_j}$ lies
		between $|t|/(2d_{m_j})$ and $1/2$. Hence the sine in the denominator of \eqref{(4.5)} has modulus at least $|t|/d_{m_j}$. Applying these	bounds in \eqref{(4.5)} and summing over $t\in\mathcal B$, we obtain
		\begin{align}\label{(4.7)}
			\notag
			\sum_{t\in\mathcal B}
			|\hat\mu_{m_j}
			(\xi+\lambda(t))|^2
			&\leq
			\frac{\pi^2\tau^2}{r_{m_j}^2d_{m_j}^2}W
			\big(
			(\frac{9\pi p_{m_j}}{32})^2
			+2d_{m_j}^2\sum_{k=1}^{\infty}\frac1{k^2}
			\big)\\
			&=
			\pi^4\tau^2W
			\big(\frac{81}{256}+\frac1{3r_{m_j}^2}\big)
			\leq\pi^4\tau^2W.
		\end{align}
		Set $\kappa_j=\kappa$ and
		$\sigma_j=a_0/(\pi^4r_{m_j}^2d_{m_j})$.
		For each $\lambda'\in\Lambda_{m_j-1}$,
		the left-hand side of \eqref{(4.6)} is at least $\sigma_j$
		times that of \eqref{(4.7)}.
		Summing over $\lambda'$ and using \eqref{(4.3)} and \eqref{(4.4)},
		we obtain \eqref{(1.8)}.
		\par
		Since $\kappa_j,\sigma_j\in(0,1]$, it remains to show that
		$\sum_{j=1}^{\infty}\kappa_j\sigma_j=\infty$.
		If $p_n\to\infty$, then $m_j=j$ and the series diverges
		by hypothesis.
		Otherwise, by our choice of $m_j$, we have $p_{m_j}=2d_{m_j}r_{m_j}\leq M$, so the terms
		$\kappa_j\sigma_j$ have a common positive lower bound.
		The conclusion follows from Theorem \ref{thm1.6}.
	\end{proof}
	
	For the measure in Theorem \ref{thm1.13}, let $K_n$ and $K_{>n}$ be the supports of $\mu_n$ and $\mu_{>n}$,
	respectively. We say that $\mu_{\{P_n^{-1}D_n\}}$ satisfies
	the no-overlap condition if $\mu_{\{P_n^{-1}D_n\}}\big((x+K_{>n})\cap(y+K_{>n})\big)=0$ for every $n\geq1$ and any two distinct points $x,y\in K_n$.
	
	\begin{lemma}\label{lem4.4}
		The measure	$\mu_{\{P_n^{-1}D_n\}}$ defined in Theorem \ref{thm1.13} satisfies the no-overlap condition.
	\end{lemma}
	
	\begin{proof}
		By the estimate in the proof of Theorem \ref{thm4.3},
		we have $K_{>n}\subseteq[0,2/P_n)$. It therefore suffices to show that distinct points of $K_n$ are separated by at least $2/P_n$.
		\par
		We prove this by induction on $n$. The case $n=1$ follows
		since any two distinct elements
		of $D_1$ differ by at least $2$. Suppose that the result holds for $n-1$. Note that $K_n=K_{n-1}+P_n^{-1}D_n$.
		For $x\in K_{n-1}$, distinct points of
		$x+P_n^{-1}D_n$ are separated by at least $2/P_n$.
		For $x,y\in K_{n-1}$ with $x<y$, the induction hypothesis gives
		$$
		y-\max(x+P_n^{-1}D_n)
		\geq\frac{2}{P_{n-1}}-\frac{p_n+2d_n-1}{P_n}
		\geq\frac{2}{P_n}.
		$$
		This completes the induction.
		Hence the translates of $K_{>n}$ by elements of $K_n$ are
		pairwise disjoint, which proves the no-overlap condition.
	\end{proof}
	Theorem \ref{thm4.3} and Lemma \ref{lem4.4} establish spectrality and the no-overlap condition, respectively. The following lemma completes the proof of Theorem \ref{thm1.13}.

	\begin{lemma}\label{lem4.5}
		With the hypothesis and notations of Theorem \ref{thm1.13}, the sequence of normalized tails $\{\nu_{>j}\}_{j=1}^{\infty}$ has no equi-positive subsequence.
	\end{lemma}
	
	\begin{proof}
		Set $\xi_0=1/2$ and $\varepsilon_j=\sup_{s\geq j}d_s^{-1/2}$. Then $\varepsilon_j\to0$ since $d_s\to\infty$. It suffices to show that
		\begin{equation}\label{(4.8)}
			\sup_{k\in\mathbb Z}|\hat\nu_{>j}(1/2+k)|
			\leq\pi\varepsilon_j,\quad j \gtrsim 1.
		\end{equation}
		Indeed, no subsequence can then satisfy \eqref{(1.11)} at $x=1/2$.
		\par
		Fix $j$ with $\varepsilon_j<1/4$ and let $k\in\mathbb Z$. By successive division, we can write
		\begin{align*}
			k=a_0+\sum_{n=1}^{m}a_np_{j+1}\cdots p_{j+n},
		\end{align*}
		where $a_n\in\{-1,\ldots,p_{j+n+1}-2\}$. Set $a_n=0$ for $n>m$ and define
		$\xi_n=(\xi_{n-1}+a_{n-1})/p_{j+n}$ for $n\geq1$. Since $p_{j+n}\geq8$ and $-1\leq a_{n-1}\leq p_{j+n}-2$,
		it follows by induction that $-1/7<\xi_n<1$.
		For $n>m$, we have $|\xi_{n+1}|\leq|\xi_n|/8$,
		and hence $\xi_n\to0$.
		By the definition of $\nu_{>j}$ and the $1$-periodicity
		of $\hat\delta_{D_{j+n}}$, we have
		\begin{align*}
			|\hat\nu_{>j}(1/2+k)|
			=\prod_{n=1}^{\infty}|\hat\delta_{D_{j+n}}(\xi_n)|.
		\end{align*}
		Since each factor lies in $[0,1]$, it suffices to bound
		one of them by $\pi\varepsilon_j$.
		\par
		If $\operatorname{dist}(2\xi_n,\mathbb Z)\geq\varepsilon_j$
		for some $n$, then the sine factor in the denominator of \eqref{(4.1)} has modulus at least $2\varepsilon_j$. Since
		$d_{j+n}\geq\varepsilon_j^{-2}$, we obtain
		$|\hat\delta_{D_{j+n}}(\xi_n)|\leq\varepsilon_j/2$.
		Otherwise, every $\xi_n$ lies within $\varepsilon_j/2$ of
		$0$, $1/2$, or $1$. These three neighborhoods are pairwise disjoint.
		Since $\xi_0=1/2$ and $\xi_n\to0$, there exists $n\geq1$
		such that $\xi_{n-1}$ lies in the neighborhood of $1/2$
		and $\xi_n$ lies in one of the other two neighborhoods.
		For this $n$, $\xi_{n-1}+\xi_n$ is within $\varepsilon_j$ of a half-integer. By \eqref{(4.1)} and the identity
		$p_{j+n}\xi_n=\xi_{n-1}+a_{n-1}$, we obtain
		\begin{align*}
			|\hat\delta_{D_{j+n}}(\xi_n)|
			\leq|\cos\pi(\xi_{n-1}+\xi_n)|
			\leq\pi\varepsilon_j.	
		\end{align*}
		In either case, the infinite product is at most $\pi\varepsilon_j$.
		Since $k\in\mathbb Z$ was arbitrary, \eqref{(4.8)} follows.
	\end{proof}
	
	At the end of this section, we provide an example illustrating
	the distinction between Theorem \ref{thm1.6} and Corollary \ref{cor1.7}.
	
	\begin{ex}\label{ex4.6}
		With the hypothesis and notations of Theorem \ref{thm1.13},
		let $d_n=2n$ and suppose that $r_n\lesssim\sqrt{\ln n}$
		for large $n$.
		Set	$\Lambda_n=L_1+\sum_{k=2}^{n}P_{k-1}L_k$,
		where $L_k$ is defined in Lemma \ref{lem4.1}. Then $\mu_{\{P_n^{-1}D_n\}}$ satisfies the {\it non-uniform criterion condition},	but \eqref{(1.9)} fails for every subsequence of $\{\Lambda_n\}$.
	\end{ex}
	\begin{proof}
		Since $r_n^2d_n\lesssim n\ln n$ for  large $n$,
		the series $\sum_{n=1}^{\infty}1/(r_n^2d_n)$ diverges.
		From the proof of Theorem \ref{thm4.3},
		$\mu_{\{P_n^{-1}D_n\}}$ satisfies the {\it non-uniform
			criterion condition}.
		\par
		To show that \eqref{(1.9)} fails for every subsequence of $\{\Lambda_n\}$, choose	$\lambda_{n-1}\in\Lambda_{n-1}$ and put
		$\lambda_n'=\lambda_{n-1}+P_n/2$.
		Since $p_n/2\in L_n$ and
		$\lambda'_n>\max\Lambda_{n-1}$,
		we have $\lambda'_n\in\Lambda_n\setminus\Lambda_{n-1}$.  For
		$|\xi|<1/16$, write
		$\eta=(\xi+\lambda_{n-1})/P_{n-1}$, so $|\eta|<1$.
		Applying \eqref{(4.1)} to the first factor in the infinite
		product for $\hat\mu_{>n}$, we obtain
		\begin{align*}
			|\hat\mu_{>n}(\xi+\lambda_n')|\leq |\cos\big(\pi (1/2+\eta/p_n ) (1+1/p_{n+1}) \big) |	\lesssim1/n.
		\end{align*}
		The last estimate holds uniformly in $\xi$ and
		$\lambda_{n-1}$ since $|\eta|<1$ and $p_n\geq8n$. Hence
		\begin{align*}
			\sup_{|\xi|\leq 1/{16}}\,
			\inf_{\lambda\in\Lambda_n\setminus\Lambda_{n-1}}
			|\hat\mu_{>n}(\xi+\lambda)|^2\lesssim n^{-2}.
		\end{align*}
		Suppose that there is a subsequence $\{\Lambda_{m_j}\}$ satisfying
		\eqref{(1.9)}. Since $\Lambda_{m_{j-1}}\subseteq\Lambda_{m_j-1}$,
		the above estimate yields $\kappa_j\lesssim m_j^{-2}\leq j^{-2}$,
		contradicting $\sum_j\kappa_j=\infty$.
	\end{proof}

\end{document}